\documentclass[sn-mathphys-num]{sn-jnl}% Math and Physical Sciences Author Year Reference Style
\usepackage{cancel}

\usepackage{setspace}
\usepackage{parskip} % bỏ thụt đầu dòng và thêm khoảng cách giữa đoạn

\usepackage{multirow}%
\usepackage{amsthm}%
\usepackage{mathrsfs}%
\usepackage[title]{appendix}%
\usepackage{xcolor}%
\usepackage{textcomp}%
\usepackage{manyfoot}%
\usepackage{booktabs}%
\usepackage{listings}%
\usepackage{lmodern}
\usepackage{placeins}
\usepackage{graphicx}
\usepackage{amsmath,amsfonts,amssymb,mathtools,amsthm}
\usepackage{url}
\usepackage{comment}
\usepackage{color}
\usepackage{float}
\usepackage[shortlabels]{enumitem}
\usepackage{multirow}
\usepackage{diagbox}
\usepackage{hyperref}
\usepackage[noabbrev,capitalise]{cleveref}

\usepackage{epstopdf}
\usepackage[normalem]{ulem}

\usepackage{algorithm}
\usepackage{algorithmic}
\usepackage{tabularray}
\UseTblrLibrary{varwidth}
\DefTblrTemplate{caption-tag}{default}{\textbf{Table\hspace{0.25em}\thetable}}
\DefTblrTemplate{caption-sep}{default}{:\enskip}
\def\tto{\;{\lower 1pt \hbox{$\rightarrow$}}\kern -10pt
	\hbox{\raise 2pt \hbox{$\rightarrow$}}\;}

\newtheorem{theorem}{Theorem}[section]
\newtheorem{proposition}[theorem]{Proposition}
\newtheorem{lemma}[theorem]{Lemma}
\newtheorem{corollary}[theorem]{Corollary}

\theoremstyle{definition}
\newtheorem{definition}[theorem]{Definition}
\newtheorem{example}[theorem]{Example}

\newtheorem{remark}[theorem]{Remark}

\begin{document}

\title[Generalized Multi-Source Weber Problems]{Generalized Multi-Source Weber Problems with Product Constraint Sets: Theory and Algorithms}

\author[1,2]{\sur{V. S. T.} \fnm{Long} }\email{vstlong@hcmus.edu.vn}

\author[3]{\sur{N. M.} \fnm{Nam} }\email{mnn3@pdx.edu}


\affil[1]{\orgdiv{Faculty of Mathematics and Computer Science}, \orgname{University of Science}, \orgaddress{\city{Ho Chi Minh City}, \country{Vietnam}}}

\affil[2]{\orgname{Vietnam National University}, \orgaddress{\city{Ho Chi Minh City}, \country{Vietnam}}}

\affil[3]{\orgdiv{Fariborz Maseeh Department of Mathematics and Statistics}, \orgname{Portland State University}, \orgaddress{\city{Portland}, \postcode{97207}, \state{Oregon}, \country{USA}}}


\abstract{Using tools of convex and variational analysis, we study generalized multi-source
	Weber problems with product-form constraint sets via Minkowski gauge functions. 
	We first establish the existence and compactness of solution sets, as well as
	uniqueness of the solution, under the closedness of the component constraint sets
	and suitable assumptions. We then establish metric well-setness, investigate Tykhonov
	well-posedness, and derive sufficient conditions for global
	error bounds. Next, a Toland--Singer dual
	formulation and explicit primal-dual optimality relations are derived. Finally, we study a constrained location--allocation algorithm
	and a proximal DC algorithm, the latter being motivated by
	the primal-dual relations. We establish boundedness of their
	iterates and DC criticality of their accumulation points
	under convex component constraints. To the best of our knowledge, most of these theoretical
	results are new even in the Euclidean setting.
} 
\keywords{Minkowski gauge function;
	generalized multi-source Weber problem;
	Tykhonov well-posedness; error bound;
	Toland--Singer duality; proximal descent algorithm}	


\pacs[MSC Classification]{49J52; 49J53; 49N15; 90C26; 90C31.}

\maketitle

\section{Introduction and problem formulation}
Location theory is a classical area of optimization concerned with determining
optimal locations for centers relative to a given set of demand points, with
applications arising in operations research, data analysis, machine learning,
pattern recognition and image processing. Among its fundamental models is the
Weber problem, whose origins can be traced back to the Fermat--Torricelli
problem. In the
multi-source version, the objective is to locate a finite number of centers so
as to minimize the total distance from each demand point to its nearest center. The resulting optimization problem is generally both
nonsmooth and nonconvex, which significantly complicates its theoretical
analysis and numerical treatment.
Owing to its practical importance, the multi-source Weber problem and its variants
have been studied extensively from both theoretical and computational perspectives; see, e.g.,
\cite{Aggarwal2014,Gunther2016,Jain2010,
	Kantardzic2011,LiuPengXieYuanPang2026,mordukhovich2011applications,Nam2017,
	Ordin2015} and the references therein. A substantial part of the literature has focused on
numerical methods, heuristic algorithms and clustering procedures.

More recently, considerable attention has been given to the qualitative and
variational analysis of multi-source Weber problems. Specifically, Yen and coauthors developed a systematic study of the existence and properties of global and local solutions, as well as the stability of the
optimal value function and the solution mappings; see
\cite{cuong2020qualitative,cuong2023global,Cuong2024,CTWYOptim}. These works
provide a deeper theoretical understanding of the problem beyond its algorithmic aspects, but they are mainly concerned with models based on the Euclidean norm. This line of research has subsequently been extended to more
general distance structures generated by Minkowski gauge functions; see, e.g.,
\cite{LNTV,LNSYkcenter,HLNY}. This framework covers, in particular, the
$\ell_1$, $\ell_2$ and $\ell_\infty$ norms, and more generally allows for
anisotropic and asymmetric distance structures that may better reflect
geometric features arising in real-world applications.

Although constrained multi-source Weber problems have been
studied from an algorithmic perspective, see, e.g., \cite{JiangEtAl2020}, a systematic
qualitative analysis of the model with general Minkowski
gauges and product-form constraints appears to be missing.
In particular, to the best of our knowledge, the existence
and qualitative properties of solutions under merely
closed component constraints, together with well-posedness,
error bounds and Toland--Singer duality, have not been
studied in a unified framework.
This paper develops such an analysis and uses the resulting
primal-dual relations to construct a proximal descent algorithm.

To motivate the study, we begin with the following illustrative example.
\begin{example}
	Let \(n=1\), \(k=2\) and let $\{a^1,a^2,a^3\}=\{-1,0,1\}.$
	Consider the closed set
	\[
	C=\{(1/t,t)\in\mathbb R^2\mid t\ge 1\}.
	\]
	The constrained multi-source Weber problem is
	\[
	\inf_{(x^1,x^2)\in C}\left\{ f(x)=\sum_{i=1}^3 \min\big\{|x^1-a^i|,\ |x^2-a^i|\big\}.\right\}\]
	For \(x=(1/t,t)\in C\), we have
	\[
	\begin{aligned}
		f(x)
		=
		\min\{|1/t+1|,\ |t+1|\}
		+\min\{|1/t|,\ |t|\} 
		+\min\{|1/t-1|,\ |t-1|\}.
	\end{aligned}
	\]
	Since \(t\ge 1\), it follows that
	\[ f(x)=1+\frac1t+\frac1t+ 1-\frac1t
	=2+\frac1t.
	\]
	Hence
	\[
	\inf_{x\in C} f(x)=2.
	\]
	However, \(f(x)=2+1/t>2\) for every \(t\ge 1\). Thus the infimum is not
	attained on \(C\), which means that the constrained multi-source Weber problem has no
	solution.
\end{example}

\begin{remark}
	The above example shows that closedness of a general
	constraint set is not sufficient to guarantee the
	existence of a solution for the constrained multi-source
	Weber problem. However, in the next section, we will
	establish the existence of solutions when the constraint
	set is a Cartesian product of nonempty closed sets.
\end{remark}

We now fix the notation used in the paper. The Euclidean space
\(\mathbb R^d\), \(d\in\mathbb N\), is equipped with the standard inner product
\[
\langle x,y\rangle=\sum_{i=1}^d x_i y_i
\]
and its associated norm \(\|x\|=\sqrt{\langle x,x\rangle}\). For any
\(c\in\mathbb R^d\) and \(R\ge0\), the closed and open Euclidean balls centered
at \(c\) with radius \(R\) are denoted by \(\mathbb B[c;R]\) and
\(\mathbb B(c;R)\), respectively. When \(c=0\) and \(R=1\), we simply write
\(\mathbb B\) instead of \(\mathbb B[0;1]\).

For vectors \(x=(x^1,\ldots,x^k)\) and \(y=(y^1,\ldots,y^k)\) in
\((\mathbb R^n)^k=\mathbb R^{nk}\), where \(x^j,y^j\in\mathbb R^n\) for all
\(j=1,\ldots,k\), we use the Euclidean norm
\[
\|x-y\|=\left(\sum_{j=1}^k\|x^j-y^j\|^2\right)^{1/2}.
\]
By convention, we adopt \(\inf\emptyset=\infty\). We also adopt the convention that a sum over an empty
index set equals zero.

Next, we recall the notion of the Minkowski gauge function, which generalizes
the Euclidean norm and plays an important role in our study.

\begin{definition}\label{rho_definition}
	Let \(F\subset\mathbb R^n\) be a nonempty compact convex set containing
	the origin in its interior. The
	 \emph{Minkowski gauge function}
	associated with \(F\) is defined by
	\begin{equation}\label{gauge}
		\rho_F(x)=\inf\{t\ge 0\mid x\in tF\},
		\quad x\in\mathbb R^n.
	\end{equation}
\end{definition}

Using the Minkowski gauge function, we formulate the generalized
multi-source Weber problem with constraint sets. Let
\(I=\{1,\ldots,m\}\) and \(J=\{1,\ldots,k\}\), where \(m,k\in\mathbb N\).
Let \(C\subset \mathbb R^{nk}\) be a constraint set of the product form
\begin{equation}\label{product_constraint}
	C=C^1\times\cdots\times C^k,
\end{equation}
where each \(C^j\subset\mathbb R^n\), \(j\in J\), is nonempty and closed.
\begin{remark}\label{Cclosed}
	Since \(C^j\subset\mathbb R^n\) is closed for each \(j\in J\), the product set
	\(C\) defined by \eqref{product_constraint} is closed in~\(\mathbb R^{nk}\);
	see, e.g., \cite[Theorem~19.6]{munkres2000topology}.
\end{remark}
Let $A=\{a^1,\ldots,a^m\}\subset\mathbb R^n$
be a finite set of distinct demand points. The goal is to find \(k\) centers
\(x^1,\ldots,x^k\in\mathbb R^n\), with $x=(x^1,\ldots,x^k)\in C,$
that minimize the total Minkowski gauge distance from the demand points to
their nearest centers. The corresponding optimization problem is formulated as
\begin{equation}\label{problem_general_constraint}
	\min_{x\in C}
	\left\{
	f(x)=\sum_{i\in I}\min_{j\in J}\rho_F(x^j-a^i)
	\right\}.
\end{equation}
Throughout the paper, we assume that
\[
m\ge 2
\quad\text{and}\quad
1\le k\le m.
\]

For $\varepsilon \geq 0$, the set of all $\varepsilon$-solutions of problem
\eqref{problem_general_constraint} is denoted by $S_\varepsilon$, that is,
\begin{equation}\label{solutionepsilon}
S_\varepsilon=\left\{
y\in C\;\middle|\; f(y)\leq \inf_{x\in C}f(x)+\varepsilon
\right\}.
\end{equation}
\begin{remark}
	\begin{enumerate}[{\rm (i)}]
		\item For $\varepsilon=0$, we write $S$ instead of $S_0$ for simplicity.
		Then, $S$ is the (exact) solution set of
		problem~\eqref{problem_general_constraint}.
		
		\item If \(F\) is the closed Euclidean unit ball, then \(\rho_F\) reduces to the
		Euclidean norm. In this case, problem~\eqref{problem_general_constraint}
		becomes the constrained multi-source Weber problem considered in
		\cite[Section~7.7, Problem~(7.88)]{Hoangtuy}. 
	\end{enumerate}
\end{remark}

The rest of the paper is organized as follows. In Section~\ref{sect2}, we study
qualitative properties of the solution set. We first establish the existence of a solution and then derive sufficient
conditions for compactness of the solution set as well as uniqueness of the solution. Section~\ref{sect3} is devoted to well-posedness and error
bounds. We establish metric well-setness and derive sufficient
conditions for Tykhonov well-posedness. We then clarify the
relationship between metric well-setness and error bounds,
and obtain sufficient conditions for global error bounds
of orders \(1/2\) and \(1\). In Section~\ref{sect4}, under
the convexity of the constraint sets, we derive a Toland--Singer dual
formulation for the constrained generalized multi-source Weber problem and
establish explicit formulas for the conjugates and subdifferentials involved,
together with primal-dual optimality relations. 
Section~\ref{Sect5} presents a constrained alternating
location--allocation algorithm and a primal-dual proximal
descent algorithm, together with their theoretical properties.
Section~\ref{sect6} reports numerical experiments.
The final section contains concluding remarks.

\section{Existence and qualitative properties of solutions}
\label{sect2}

In this section, we study several qualitative properties of the solution set of
problem \eqref{problem_general_constraint}. For the relevant background from
convex and variational analysis, we refer the reader to
\cite{Bauschke,mordukhovich2023easy,r,RockafellarWets1998,Hoangtuy}.

Let $F$ be a set as in Definition \ref{rho_definition}. Recall that the \emph{polar set} of $F$ is defined by
\[
F^\circ = \{y \in \mathbb{R}^n \mid \langle y,x\rangle \le 1 \text{ for all } x \in F\}.\]
Set
\[
\|F\| = \sup\{\|x\| \mid x \in F\}\quad\text{and}\quad 
\|F^\circ\| = \sup\{\|y\| \mid y \in F^\circ\}.
\]

The following lemma collects several fundamental properties of the Minkowski gauge function that will be used throughout the paper.

\begin{lemma}\label{lemmarho0} {\rm (See \cite[Proposition 2.1]{colombo2004subgradient}, \cite[Lemma~4.1]{long2021new} and \cite[Theorem~6.14 and Proposition~6.18]{mordukhovich2023easy})}
	Let $\rho_F$ be the Minkowski gauge function defined in \eqref{gauge}. Then the following properties hold:
	\begin{enumerate}
		\item [{\rm (i)}] $\rho_F(\alpha x) =\alpha\rho_F(x)$ for all $\alpha \geq0$,  $x\in \mathbb{R}^n$.
		\item [{\rm (ii)}] $\rho_F(x+y)\leq \rho_F(x)+\rho_F(y)$ for all $x,y\in \mathbb{R}^n$.
		\item [{\rm (iii)}] $\rho_F(x)=0\;\text{ if and only if }\; x=0.$
		\item [{\rm (iv)}]  $\rho_F$ is $\|F^\circ\|$-Lipschitz continuous on $\mathbb{R}^n$.
		\item [{\rm (v)}] $x\in \operatorname{bd} F$ if and only if $\rho_F(x)=1$, 	where \(\operatorname{bd}F\) denotes the boundary of \(F\).  
		\item [{\rm (vi)}] $\rho_{F^\circ}(v)=\max\limits_{u\in F}\langle v,u\rangle$ for all $v\in \mathbb{R}^n.$
		\item [{\rm (vii)}] $\dfrac{\rho_F(x)}{\|F^\circ\|}\leq \|x\|\leq \|F\|\rho_F(x)$ for all $x\in\mathbb{R}^n.$
		\item [{\rm (viii)}] $\rho_F (x)\leq \|F\|\|F^{\circ}\|\rho_F(-x)$ for all $x\in \mathbb{R}^n$.
	\end{enumerate}
\end{lemma}

We are now in a position to prove the existence of solutions to Problem \eqref{problem_general_constraint}.

\begin{theorem}\label{thm_existence_product_closed}
The	exact solution set $S$ of problem ~\eqref{problem_general_constraint}
is nonempty and closed.
\end{theorem}
\begin{proof}
		By Lemma~\ref{lemmarho0}(iv) and \eqref{gauge},
	the function \(\rho_F\) is continuous and nonnegative on \(\mathbb R^n\).
	It follows from \eqref{problem_general_constraint} that \(f\) is also continuous
	and nonnegative on \(\mathbb R^{nk}\). Hence 
	\begin{equation}\label{key5}
		\alpha=\inf_{x\in C} f(x)
	\end{equation}
	is finite and nonnegative. Let \(\{x_r\}\subset C\) be a minimizing
	sequence, where
	\[
	x_r=(x_r^1,\ldots,x_r^k)\in C^1\times\cdots\times C^k.
	\]
	Then we have 
	\begin{equation}\label{minsequence}
		f(x_r)\to \alpha.
	\end{equation}
	Since \(J\) is finite, passing to a subsequence if necessary, we may assume
	that for each \(j\in J\), either the sequence \(\{x_r^j\}\) is bounded or $\|x_r^j\|\to\infty.$
	Define
	\[
	J_b=\big\{j\in J\mid \{x_r^j\}\ \text{is bounded}\big\}\quad\text{and}\quad
	J_u=J\setminus J_b .
	\]
	We first show that \(J_b\ne\emptyset\). Suppose on the contrary that
	\(J_b=\emptyset\). Then \(\|x_r^j\|\to\infty\) for all \(j\in J\).	Since \(I\) is finite, Lemma~\ref{lemmarho0} (vii) gives
	\[
	\|F\|\rho_F(x_r^j-a^i)
	\ge
	\|x_r^j-a^i\|
	\to\infty
	\quad\text{for all } i\in I\text{ and }\ j\in J.
	\]
	By the boundedness of $F$ and the finiteness of $J$, we obtain
	\[
	\min_{j\in J}\rho_F(x_r^j-a^i)\to\infty
	\quad\text{for all } i\in I.
	\]
	Consequently, \(f(x_r)\to\infty\), which contradicts
	\eqref{minsequence}. Thus \(J_b\ne\emptyset\).
		By \eqref{minsequence}, there exists \(M>0\) such that for all sufficiently large \(r\), $f(x_r)\le M.$
	Therefore, for every \(i\in I\), 
	\[
	\min_{j\in J}\rho_F(x_r^j-a^i)\le f(x_r)\le M.
	\]
	On the other hand, if \(j\in J_u\), then again Lemma~\ref{lemmarho0} (vii) and the boundedness of $F$
	imply that
	\[
	\rho_F(x_r^j-a^i)\to\infty
	\quad\text{for every } i\in I.
	\]
	Since both \(I\) and \(J_u\) are finite, we may assume, by discarding
	finitely many terms if necessary, that
	\[
	\rho_F(x_r^j-a^i)>M
	\quad
	\text{for all } j\in J_u\text{ and all } i\in I.
	\]
	Therefore, for all sufficiently large \(r\),
	\begin{equation}\label{key1}
	\min_{j\in J}\rho_F(x_r^j-a^i)=\min_{j\in J_b}\rho_F(x_r^j-a^i)\quad\text{for every }i\in I.
\end{equation}
	For every \(j\in J_u\), choose and fix a point \(\omega^j\in C^j\). Define $\widetilde x_r=(\widetilde x_r^1,\ldots,\widetilde x_r^k)$
	by
	\begin{equation}\label{key2}
	\widetilde x_r^j=\begin{cases}
		x_r^j &\text{ if } j\in J_b,\\
		\omega^j &\text{ if } j\in J_u.
	\end{cases}
	\end{equation}
	By the product structure of \(C\), we have \(\widetilde x_r\in C\) for all
	\(r\). Moreover, the sequence \(\{\widetilde x_r\}\) is bounded. Since \(C\) is closed, this sequence has a convergent subsequence, not relabeled, such
	that 
	\begin{equation}\label{key3}
	\widetilde x_r\to \bar x\in C.
	\end{equation}
		Using \eqref{key2} and \eqref{key1}, for all sufficiently large \(r\), we get
	\[
	\begin{aligned}
		f(\widetilde x_r)
		&=
		\sum_{i\in I}
		\min_{j\in J}\rho_F(\widetilde x_r^j-a^i) \\
		&\le
		\sum_{i\in I}
		\min_{j\in J_b}\rho_F(\widetilde{x}_r^j-a^i)\\
		&=
		\sum_{i\in I}
		\min_{j\in J_b}\rho_F(x_r^j-a^i)=f(x_r).
	\end{aligned}
	\]
	 Combining this with \eqref{key3}, \eqref{minsequence} and the continuity of \(f\), we obtain
	\[
	f(\bar x)=	\lim_{r\to\infty}f(\widetilde x_r)
	\le \lim_{r\to\infty}f(x_r)=\alpha.
	\]
	This together with \eqref{key5} and \eqref{key3} implies that $f(\bar x)=\alpha.$
Thus \(\bar x\in S\), and so \(S\) is nonempty.

Finally, since \(f\) is continuous and \(C\)
is closed, the solution set
\[
S=C \cap
\left\{x\in\mathbb R^{nk}\mid f(x)=\alpha\right\}
\]
is closed. This completes the proof.
\end{proof}
\begin{remark}
\begin{enumerate} [(i)]
	\item When \(C=\mathbb R^{nk}\), Theorem~\ref{thm_existence_product_closed}
	reduces to \cite[Theorem~3.2]{LNTV}. Moreover, the proof of
	Theorem~\ref{thm_existence_product_closed} is different from that in
	\cite{LNTV}.
	 
	\item It is known that the exact solution set of the unconstrained generalized
	multi-source Weber problem is compact; see \cite[Theorem~3.5]{LNTV}.
	However, the following example shows that the exact solution set \(S\) of problem
	\eqref{problem_general_constraint} may fail to be compact in general.
\end{enumerate}
\end{remark}

\begin{example}	
	Let \(n=1\), \(k=2\), \(A=\{0,1\}\) and \(F=[-1,1]\). Then
	\[
	\rho_F(t)=|t|,\quad t\in\mathbb R.
	\]
	Let $C=C^1\times C^2$, where $C^1=\{0\}$ and
	$C^2=[2,\infty)$.
	For any \(x=(0,t)\in C\), with \(t\ge 2\), we have
	\[
	f(0,t)=	\min\{|0-0|,\ |t-0|\}+	\min\{|0-1|,\ |t-1|\}=	0+1=1.\]
	 Therefore, every point of \(C\) is a solution, that is,
	\[
	S=C=\{0\}\times[2,\infty).
	\]
	We see that \(S\) is closed but unbounded, and hence not compact.
\end{example}

The following notion was originally introduced for the Euclidean norm in
\cite{cuong2020qualitative,cuong2023global}. It was later extended to
Minkowski gauge functions in \cite{LNSYkcenter,LNTV}.

\begin{definition}\label{defattractive}
	Let \(x=(x^1,\ldots,x^k)\in C\). We say that the component \(x^\ell\) of $x$ is
	 \textit{attractive} if the set
	\begin{equation}\label{attractiveset}
	A[x^\ell]=\left\{ i\in I\mid
	\rho_F(x^\ell-a^i)=\min_{j\in J}\rho_F(x^j-a^i)\right\},
	\end{equation}
	called the \textit{attraction set} of $x^\ell$,	is nonempty.
\end{definition}

For any~$c \in \mathbb{R}^n$ and~$R \geq 0$, the generalized closed ball is defined by
\begin{equation}\label{geneball}
	\mathbb{B}_F[c; R] = \big\{x \in \mathbb{R}^n \mid \rho_F(x - c) \leq R\big\}.
\end{equation}

\begin{lemma}\label{lemmacompact}
	(\cite[Lemma 3.1]{LNTV}) The generalized closed ball $\mathbb B_F[c;r]$ is compact.
\end{lemma}

\begin{remark}\label{remarkcompact}
	It follows from Tychonoff's Theorem (see, e.g., \cite[Chapter~5, Theorem~13]{kelly}) that  if $Q\subset \mathbb{R}^n$ is compact, then the set  $Q^k = Q \times \dots \times Q$ is also compact in the product space $\mathbb{R}^{nk}$.
\end{remark}

Now we provide a sufficient condition for compactness of
the $\varepsilon$-solution set \(S_\varepsilon\) of problem \eqref{problem_general_constraint}.

\begin{proposition}\label{thm_compact_epsilon_solution_set}
	Let \(\varepsilon\geq0\). 
	Assume that for every \(x=(x^1,\ldots,x^k)\in S_\varepsilon\), all components \(x^\ell\),
	\(\ell\in J\), are attractive. Then
	\begin{equation}\label{compactcomponent}
		S_\varepsilon\subset\left(\bigcup_{i\in I}\mathbb B_F[a^i;\alpha+\varepsilon]
		\right)^k,
	\end{equation}
	where $\alpha=\min_{x\in C} f(x).$
	Consequently, the $\varepsilon$-solution set \(S_\varepsilon\) of problem
	\eqref{problem_general_constraint} is compact.
\end{proposition}

\begin{proof}
	We first show that the inclusion~\eqref{compactcomponent} holds. By Theorem~\ref{thm_existence_product_closed}, the continuity of \(f\) and the closedness of \(C\), the \(\varepsilon\)-solution set \(S_\varepsilon\) is nonempty and closed.
	Take any $x=(x^1,\ldots,x^k)\in S_\varepsilon$ and
	fix \(\ell\in J\). Since \(x^\ell\) is attractive, there
	exists \(i_\ell\in I\) such that
	\begin{equation}\label{key13}
		\rho_F(x^\ell-a^{i_\ell})
		=
		\min_{j\in J}\rho_F(x^j-a^{i_\ell}).
	\end{equation}	
	Note that every term in the objective function $f$ is nonnegative. Therefore, we have
	\[
	\min_{j\in J}\rho_F(x^j-a^{i_\ell})
	\le
	\sum_{i\in I}\min_{j\in J}\rho_F(x^j-a^i)
	=f(x)\leq\alpha+\varepsilon,
	\]
	where the last inequality holds by \eqref{solutionepsilon}.
	Combining this with \eqref{key13}, we obtain 
	\[
	\rho_F(x^\ell-a^{i_\ell})\leq\alpha+\varepsilon.
	\]
	By the definition of the generalized closed ball in \eqref{geneball}, this
	means that
	\[
	x^\ell\in \mathbb B_F[a^{i_\ell};\alpha+\varepsilon].
	\]
	Since \(\ell\in J\) was arbitrary, we conclude that \eqref{compactcomponent} holds. 
	
	Finally, it follows from Lemma~\ref{lemmacompact}, the finiteness of \(I\),
	and Remark~\ref{remarkcompact} that the set
	\[
	\left(
	\bigcup_{i\in I}\mathbb B_F[a^i;\alpha+\varepsilon]
	\right)^k
	\]
	is compact in \(\mathbb R^{nk}\). Since \(S_\varepsilon\) is closed and contained in this
	compact set, \(S_\varepsilon\) is compact. This completes the proof.
\end{proof}

\begin{remark}
	It is interesting to observe that the unconstrained generalized multi-source
	Weber problem is invariant under permutations of the centers. Indeed, if
	\(x=(x^1,\ldots,x^k)\) is a solution, then
	\(x^\sigma=(x^{\sigma(1)},\ldots,x^{\sigma(k)})\) is also a solution for
	every permutation \(\sigma\) of \(J\). In the constrained setting, this
	symmetry may be broken by the constraint set \(C\), and the constrained
	generalized multi-source Weber problem \eqref{problem_general_constraint} may admit a unique solution.
\end{remark}

We now provide sufficient conditions for the uniqueness of the solution to problem~\eqref{problem_general_constraint}, which will be useful for establishing Tykhonov well-posedness in the next section.

\begin{theorem}\label{prop_unique_constrained}
	Consider problem~\eqref{problem_general_constraint}. Assume that
	\(C^j\) is convex for every \(j\in J\). Assume further that the following
	conditions hold:
	\begin{enumerate}
		\item[{\rm (i)}] For every \(x\in C\),
		\[
		A[x^{j_1}]\cap A[x^{j_2}]=\emptyset
		\quad\text{whenever }j_1,j_2\in J\text{ and }j_1\neq j_2,
		\]
		where \(A[x^{j_1}]\) and \(A[x^{j_2}]\), defined in
		\eqref{attractiveset}, are the attraction sets of \(x^{j_1}\) and
		\(x^{j_2}\), respectively.
		
		\item[{\rm (ii)}] For every distinct \(x,y\in C\), there exist
		\(\bar j\in J\) and \(\bar i\in A[x^{\bar j}]\) such that
		\begin{equation}\label{strictinequality}
			\rho_F\left(\frac{x^{\bar j}+y^{\bar j}}{2}-a^{\bar i}\right)
			<
			\frac12\rho_F(x^{\bar j}-a^{\bar i})
			+
			\frac12\rho_F(y^{\bar j}-a^{\bar i}).
		\end{equation}
	\end{enumerate}
	Then problem~\eqref{problem_general_constraint} has a unique solution.
\end{theorem}

\begin{proof}
	By Theorem~\ref{thm_existence_product_closed}, problem~\eqref{problem_general_constraint}
	has at least one solution. Fix \(\bar x=(\bar x^1,\ldots,\bar x^k)\in S\) and define
	\[
	I_j=A[\bar x^j]\quad\text{for }j\in J.
	\]
	By condition~{\rm (i)}, the sets \(I_j\), \(j\in J\), are pairwise disjoint.
	Moreover, since every \(i\in I\) belongs to at least one attraction set
	\(A[\bar x^j]\), \(j\in J\), we have
	\begin{equation}\label{partition_attraction}
		I=I_1\cup\cdots\cup I_k.
	\end{equation}
	
	We claim that
	\begin{equation}\label{constant_attraction}
		A[x^j]=I_j\quad\text{for all }x\in C\text{ and }j\in J.
	\end{equation}
	Indeed, fix any \(x\in C\) and \(i\in I\). By \eqref{partition_attraction},
	there exists a unique \(j_0\in J\) such that
	\(i\in I_{j_0}=A[\bar x^{j_0}]\).
	For \(\lambda\in[0,1]\), set
	\[
	x_\lambda=(1-\lambda)\bar x+\lambda x.
	\]
	Since $C=C^1\times\cdots\times C^k,$
	the convexity of \(C^j\) for every \(j\in J\) is equivalent to the convexity of \(C\).
	Hence \(x_\lambda\in C\) for all \(\lambda\in[0,1]\). For each \(j\in J\), define
	\begin{equation}\label{tapEj}
		E_j=\{\lambda\in[0,1]\mid i\in A[x_\lambda^j]\}.
	\end{equation}
	For every \(\lambda\in[0,1]\), the minimum $\min_{j\in J}\rho_F(x_\lambda^j-a^i)$
	is attained, and hence \(i\in A[x_\lambda^j]\) for some \(j\in J\).
	Therefore,
	\[
	[0,1]=\bigcup_{j\in J}E_j.
	\]
	If \(E_{j_1}\cap E_{j_2}\neq\emptyset\) for some distinct
	\(j_1,j_2\in J\), then by \eqref{tapEj} there exists
	\(\lambda\in[0,1]\) such that
	\[
	i\in A[x_\lambda^{j_1}]\cap A[x_\lambda^{j_2}],
	\]
	which contradicts condition~{\rm (i)}. Hence, the sets
	\(E_j\), \(j\in J\), are pairwise disjoint.
	Furthermore, if \(\lambda\in E_j\), then by \eqref{tapEj},
	\(i\in A[x_\lambda^j]\). By condition~{\rm (i)}, \(i\notin
	A[x_\lambda^\ell]\) for every \(\ell\neq j\). Hence,
	\[
	\rho_F(x_\lambda^j-a^i)<\rho_F(x_\lambda^\ell-a^i)
	\quad\text{for all }\ell\in J\setminus\{j\}.
	\]
	By the continuity of \(\rho_F\), these strict inequalities remain valid for all
	parameters sufficiently close to~\(\lambda\). Thus, each \(E_j\) is relatively open in
	\([0,1]\). Since \([0,1]\) is connected and the sets \(E_j\), \(j\in J\), form a pairwise
	disjoint relatively open covering of \([0,1]\), exactly one of them is nonempty.
	By \eqref{tapEj}, \(0\in E_{j_0}\). Hence \(E_{j_0}=[0,1]\), and so
	\(1\in E_{j_0}\). This implies \(i\in A[x^{j_0}]\). Since \(x\in C\) and
	\(i\in I\) were arbitrary, we have
	\begin{equation}\label{inclusion_attraction}
		I_j\subset A[x^j]\quad\text{for every }j\in J.
	\end{equation}
	By condition~{\rm (i)}, the definition of the attraction sets and
	\eqref{partition_attraction}, both families \(\{A[x^j]\}_{j\in J}\) and
	\(\{I_j\}_{j\in J}\) are pairwise disjoint and have union \(I\).
	Hence, the inclusion \eqref{inclusion_attraction} implies
	\(I_j=A[x^j]\) for every \(j\in J\), which proves~\eqref{constant_attraction}.
	
	It follows from \eqref{partition_attraction} and \eqref{constant_attraction} that
	\begin{equation}\label{representation_unique}
		f(x)=\sum_{j\in J}\sum_{i\in I_j}\rho_F(x^j-a^i)
		\quad\text{for all }x\in C.
	\end{equation}
	
	Suppose on the contrary that \(x,y\in S\) are distinct. Since \(C\) is convex, $(x+y)/2\in C$.
	Moreover,
	\begin{equation}\label{bdtchat}
		f(x)=f(y)=\min_{z\in C}f(z).
	\end{equation}
	By condition~{\rm (ii)}, there exist \(\bar j\in J\) and
	\(\bar i\in A[x^{\bar j}]=I_{\bar j}\) such that \eqref{strictinequality} holds. Meanwhile, it follows from
	Lemma~\ref{lemmarho0}{\rm (i)} and {\rm(ii)} that for every
	\(j\in J\) and \(i\in I_j\) with \((j,i)\neq(\bar j,\bar i)\), we have
	\[
	\rho_F\left(\frac{x^j+y^j}{2}-a^i\right)
	\leq
	\frac12\rho_F(x^j-a^i)
	+
	\frac12\rho_F(y^j-a^i).
	\]
Combining these inequalities with \eqref{strictinequality} and
\eqref{representation_unique}, we get
	\begin{align*}
		f\left(\frac{x+y}{2}\right)
		&=
		\sum_{j\in J}\sum_{i\in I_j}
		\rho_F\left(\frac{x^j+y^j}{2}-a^i\right)\\
		&<
		\frac12\sum_{j\in J}\sum_{i\in I_j}\rho_F(x^j-a^i)
		+
		\frac12\sum_{j\in J}\sum_{i\in I_j}\rho_F(y^j-a^i)\\
		&=
		\frac12f(x)+\frac12f(y).
	\end{align*}
	Together with \eqref{bdtchat}, this yields
	\[
	f\left(\frac{x+y}{2}\right)
	<
	\min_{z\in C}f(z),
	\]
	which is impossible since $(x+y)/2\in C$. Therefore, problem~\eqref{problem_general_constraint}
	has a unique solution.
\end{proof}

To establish another sufficient condition for the uniqueness of solutions, we first recall the following notions of strict convexity.

\begin{definition}\label{def_strict_convexity}
	\begin{enumerate}[{\rm (i)}]
		\item A set \(\Omega\subset\mathbb R^n\) is said to be \emph{strictly convex} if, for any distinct \(u,v\in\Omega\) and any \(\lambda\in(0,1)\),
		\[
		\lambda u+(1-\lambda)v\in\operatorname{int}\Omega,
		\]
		where $\operatorname{int}\Omega$ denotes the interior of $\Omega.$
		\item Let \(\Omega\subset\mathbb R^n\) be convex. A function \(\varphi:\Omega\to\mathbb R\) is said to be \emph{strictly convex} if, for any distinct \(u,v\in\Omega\) and any \(\lambda\in(0,1)\),
		\[
		\varphi(\lambda u+(1-\lambda)v)
		<
		\lambda\varphi(u)+(1-\lambda)\varphi(v).
		\]
	\end{enumerate}
\end{definition}

Inspired by \cite[Theorem~5.7]{HLNY}, we derive the following consequence
of Theorem~\ref{prop_unique_constrained}, which provides a more
verifiable sufficient condition for the uniqueness of the solution.

\begin{corollary}\label{cor_unique_strict}
	Consider problem~\eqref{problem_general_constraint}. Assume that \(F\)
	is strictly convex and \(C^j\) is convex for every \(j\in J\). Assume
	further that condition~{\rm (i)} of Theorem~\ref{prop_unique_constrained}
	holds and, for every \(j\in J\) and \(x\in C\), the demand points
	\(\{a^i\mid i\in A[x^j]\}\) are not collinear. Then
	problem~\eqref{problem_general_constraint} has a unique solution.
\end{corollary}

\begin{proof}
	Let \(x,y\in C\) with \(x\neq y\). Then \(x^j\neq y^j\) for some
	\(j\in J\). Since the demand points
	\(\{a^i\mid i\in A[x^j]\}\) are not collinear, there exists \(i\in A[x^j]\) such that
	\begin{equation}\label{not_on_line}
		a^i\neq x^j+t(y^j-x^j)
		\quad\text{for every }t\in\mathbb R.
	\end{equation}
	Therefore, \(x^j-a^i\) and \(y^j-a^i\) are linearly independent.
	Set
	\begin{equation}\label{set}
		\gamma=\rho_F(x^j-a^i)\quad\text{and}\quad \beta=\rho_F(y^j-a^i).
	\end{equation}
	By \eqref{not_on_line}, we have \(x^j-a^i\neq0\) and
	\(y^j-a^i\neq0\), and hence \(\gamma,\beta>0\). It follows from
	Lemma~\ref{lemmarho0}(v) that
	\[
	\frac{x^j-a^i}{\gamma},\frac{y^j-a^i}{\beta}\in\operatorname{bd}F.
	\]
	Observe that
	\[
	\frac{x^j-a^i}{\gamma}\neq\frac{y^j-a^i}{\beta},
	\]
	since otherwise
	\[
	x^j-a^i=\frac{\gamma}{\beta}(y^j-a^i),
	\]
	contradicting the linear independence of \(x^j-a^i\) and \(y^j-a^i\).
	Since
	\[
	\frac{\gamma}{\gamma+\beta},\;\frac{\beta}{\gamma+\beta}\in(0,1),
	\]
	the strict convexity of \(F\) and Definition~\ref{def_strict_convexity}(i) yield
	\[
	\frac{x^j-a^i+y^j-a^i}{\gamma+\beta}
	=
	\frac{\gamma}{\gamma+\beta}\frac{x^j-a^i}{\gamma}
	+
	\frac{\beta}{\gamma+\beta}\frac{y^j-a^i}{\beta}
	\in\operatorname{int}F.
	\]
Combining this with the definition of \(\rho_F\) and
Lemma~\ref{lemmarho0}(v) yields
\[
\rho_F\left(\frac{x^j-a^i+y^j-a^i}{\gamma+\beta}\right)<1.
\]	
Then Lemma~\ref{lemmarho0}(i) and \eqref{set} give us
$$\rho_F\left(\frac{x^j+y^j}{2}-a^i\right)
		<\frac12\rho_F(x^j-a^i)+\frac12\rho_F(y^j-a^i),$$
	which implies that condition~{\rm (ii)} of Theorem~\ref{prop_unique_constrained}
	is satisfied. Then the conclusion follows from that theorem.
\end{proof}

\section{Well-posedness and error bounds}\label{sect3}
In this section, we study well-posedness properties of problem~\eqref{problem_general_constraint} and their relationships with error bounds.

Given a nonempty set $\Omega \subset \mathbb R^d$, the distance function associated with this set is defined
by 
$$d(x,\Omega)=\inf\{\|x-y\|\mid y\in \Omega\},\quad x\in \mathbb{R}^d.$$
Put
\begin{equation}\label{giatritoiuu}
\alpha=\min_{x\in C}f(x).
\end{equation}

Following \cite{Tikhonov1966}, the notion of Tykhonov well-posedness for
problem~\eqref{problem_general_constraint} is stated as follows.

\begin{definition}\label{def_tykhonov_wellposed}
	Problem~\eqref{problem_general_constraint} is said to be
	\emph{Tykhonov well-posed} if it has a unique solution
	\(\bar x\in C\) and, for every sequence \(\{x_r\}\subset C\) satisfying $f(x_r)\to f(\bar x),$
	one has \(x_r\to\bar x\).
\end{definition}

The notion in Definition~\ref{def_tykhonov_wellposed} can be
	extended to the case where the solution is not necessarily
	unique, see \cite[Definition~2.1]{penot}.
	
	\begin{definition}\label{def_generalized_tykhonov}
		Problem~\eqref{problem_general_constraint} is said to be
		\emph{metrically well-set} if \(S\neq\emptyset\) and,
		for every sequence \(\{x_r\}\subset C\) satisfying
		\(f(x_r)\to\alpha\), one has \(d(x_r,S)\to0\).
	\end{definition}
	
	We next show that the product structure of \(C\) ensures
	metric well-setness without any additional assumptions.
	
	\begin{theorem}\label{thm_generalized_tykhonov}
		Problem~\eqref{problem_general_constraint} is
		metrically well-set.
	\end{theorem}
	
	\begin{proof}
		By Theorem~\ref{thm_existence_product_closed},
		we have \(S\neq\emptyset\).
		Let \(\{x_r\}\subset C\) satisfy \(f(x_r)\to\alpha\),
		where \(\alpha\) is defined by~\eqref{giatritoiuu}.
		Suppose on the contrary that \(d(x_r,S)\not\to0\).
		Then, passing to a subsequence if necessary,
		we may assume that there exists \(\delta>0\) such that
		\[
		d(x_r,S)\geq\delta
		\quad\text{for all }r.
		\]
		
		For every \(r\) and \(i\in I\), choose
		\[
		s_{r,i}\in
		\operatorname*{argmin}_{j\in J}\rho_F(x_r^j-a^i).
		\]
		Since each \(s_{r,i}\) belongs to \(J=\{1,\ldots,k\}\),
		there are at most \(k^m\) possible tuples
		\((s_{r,1},\ldots,s_{r,m})\).
		Hence one of these tuples occurs infinitely often.
		Passing to a subsequence and keeping the same notation,
		we may therefore assume that
		\[
		s_{r,i}=s_i
		\quad\text{for all }r\text{ and }i\in I.
		\]
		For each \(j\in J\), define
		\[
		I_j=\{i\in I\mid s_i=j\},
		\qquad
		J_+=\{j\in J\mid I_j\neq\emptyset\}.
		\]
		Since each \(i\in I\) has exactly one selected index
		\(s_i\in J\), it belongs to exactly one of the sets \(I_j\).
		Thus these sets are pairwise disjoint and
		\[I=\bigcup_{j\in J}I_j.\] Moreover,
		\[
		f(x_r)
		=\sum_{j\in J_+}\sum_{i\in I_j}
		\rho_F(x_r^j-a^i)
		\quad\text{for all }r.
		\]
		Fix \(j\in J_+\) and choose \(i_j\in I_j\).
		Since all terms in the preceding sum are nonnegative,
		Lemma~\ref{lemmarho0}(vii) gives
		\[
		\|x_r^j-a^{i_j}\|
		\leq
		\|F\|\rho_F(x_r^j-a^{i_j})
		\leq
		\|F\|f(x_r).
		\]
		As \(f(x_r)\to\alpha\), the sequence
		\(\{x_r^j\}\) is bounded for every \(j\in J_+\).
		Since \(J_+\) is finite and each \(C^j\) is closed,
		passing to a further subsequence if necessary,
		we may assume that
		\[
		x_r^j\to\bar x^j\in C^j
		\quad\text{for every }j\in J_+.
		\]
		By the continuity of \(\rho_F\), we obtain
		\[
		\sum_{j\in J_+}\sum_{i\in I_j}
		\rho_F(\bar x^j-a^i)
		=\lim_{r\to\infty}f(x_r)
		=\alpha.
		\]
		
		For every \(r\), define
		\(y_r=(y_r^1,\ldots,y_r^k)\) by
		\[
		y_r^j=
		\begin{cases}
			\bar x^j & \text{ if } j\in J_+,\\
			x_r^j & \text{ if } j\in J\setminus J_+.
		\end{cases}
		\]
		By the product structure of \(C\), we have \(y_r\in C\).
		Furthermore,
		\[
		\begin{aligned}
			\alpha
			&\leq f(y_r)\\
			&=\sum_{j\in J_+}\sum_{i\in I_j}
			\min_{\ell\in J}\rho_F(y_r^\ell-a^i)\\
			&\leq
			\sum_{j\in J_+}\sum_{i\in I_j}
			\rho_F(y_r^j-a^i)\\
			&=
			\sum_{j\in J_+}\sum_{i\in I_j}
			\rho_F(\bar x^j-a^i)
			=\alpha.
		\end{aligned}
		\]
		Thus \(y_r\in S\) for every \(r\). Consequently,
		\[
		\delta
		\leq d(x_r,S)
		\leq\|x_r-y_r\|
		=
		\left(
		\sum_{j\in J_+}\|x_r^j-\bar x^j\|^2
		\right)^{1/2}
		\to0,
		\]
		which is a contradiction.
		Therefore, \(d(x_r,S)\to0\), and the problem is
		metrically well-set.
	\end{proof}
	
	We now obtain the following consequence for
	Tykhonov well-posedness.
	
	\begin{corollary}\label{prop_tykhonov_wellposed}
		Under the assumptions of
		Theorem~\ref{prop_unique_constrained},
		problem~\eqref{problem_general_constraint}
		is Tykhonov well-posed.
	\end{corollary}
	
	\begin{proof}
		By Theorem~\ref{prop_unique_constrained},
		problem~\eqref{problem_general_constraint}
		has a unique solution \(\bar x\in C\).
		Let \(\{x_r\}\subset C\) satisfy
		\[f(x_r)\to f(\bar x)=\alpha.\]
		By Theorem~\ref{thm_generalized_tykhonov},
		we have \(d(x_r,S)\to0\).
		Since \(S=\{\bar x\}\), it follows that
		\[
		\|x_r-\bar x\|=d(x_r,S)\to0.
		\]
		Thus the problem is Tykhonov well-posed.
\end{proof}

We next study error bounds,
which provide quantitative estimates of the distance
to the solution set.

\begin{definition}\label{def_holder_error_bound}
	Let \(\gamma\in(0,1]\). Problem~\eqref{problem_general_constraint} is said to have a \emph{global error bound of order \(\gamma\)} if there exists \(\kappa>0\) such that
	\begin{equation}\label{holder_error_bound}
		d(x,S)\leq\kappa\big(f(x)-\alpha\big)^\gamma
		\quad\text{for all }x\in C.
	\end{equation}
	When \(\gamma=1\), \eqref{holder_error_bound} is called a \emph{global linear error bound}.
\end{definition}

\begin{remark}\label{rem_wellset_error_bound}
	Problem~\eqref{problem_general_constraint} is metrically
	well-set if and only if
	\begin{equation}\label{wellset_epsilon_solution}
		\lim_{\varepsilon\downarrow0}
		\sup_{x\in S_\varepsilon}d(x,S)=0.
	\end{equation}
	Indeed, suppose that the problem is metrically well-set
	but~\eqref{wellset_epsilon_solution} does not hold.
	Then there exist \(\delta>0\), a sequence
	\(\varepsilon_r\downarrow0\) and \(x_r\in S_{\varepsilon_r}\)
	such that
	\[
	d(x_r,S)\geq\delta
	\quad\text{for all }r.
	\]
	However,
	\[
	0\leq f(x_r)-\alpha\leq\varepsilon_r\to0,
	\]
	which contradicts metric well-setness.
	
	Conversely, suppose that~\eqref{wellset_epsilon_solution}
	holds and let \(\{x_r\}\subset C\) satisfy
	\(f(x_r)\to\alpha\). Put
	\[
	\varepsilon_r=f(x_r)-\alpha+\frac{1}{r}.
	\]
	Then \(\varepsilon_r>0\), \(\varepsilon_r\to0\) and
	\(x_r\in S_{\varepsilon_r}\). Hence
	\[
	d(x_r,S)
	\leq\sup_{x\in S_{\varepsilon_r}}d(x,S)\to0.
	\]
	
	If the problem has a global error bound of order
	\(\gamma\in(0,1]\) with constant \(\kappa>0\), then
	\[
	x\in S_\varepsilon
	\quad\Longrightarrow\quad
	d(x,S)\leq\kappa\bigl(f(x)-\alpha\bigr)^\gamma
	\leq\kappa\varepsilon^\gamma,
	\]
	and therefore
	\begin{equation}\label{error_bound_epsilon_estimate}
		\sup_{x\in S_\varepsilon}d(x,S)
		\leq\kappa\varepsilon^\gamma
		\quad\text{for all }\varepsilon\geq0.
	\end{equation}
	Thus a global error bound implies metric well-setness
	and provides a quantitative estimate
	for~\eqref{wellset_epsilon_solution}.
\end{remark}

By Theorem~\ref{thm_generalized_tykhonov},
property~\eqref{wellset_epsilon_solution} holds for
problem~\eqref{problem_general_constraint}.
We next give sufficient conditions under which the
quantitative estimate~\eqref{error_bound_epsilon_estimate}
holds with \(\gamma=1/2\).

\begin{proposition}\label{prop_euclidean_error_bound}
	Consider problem~\eqref{problem_general_constraint} with
	\(\rho_F\) being the Euclidean norm. Assume that \(C^j\)
	is nonempty, compact and convex for every \(j\in J\).
	Assume further that the following conditions hold:
	\begin{enumerate}
		\item[(i)] For every \(x\in C\),
		\[
		A[x^{j_1}]\cap A[x^{j_2}]=\emptyset
		\quad\text{whenever }j_1,j_2\in J
		\text{ and }j_1\neq j_2.
		\]
		\item[(ii)] For every \(x\in C\) and \(j\in J\),
		the demand points \(\{a^i\mid i\in A[x^j]\}\)
		are not collinear.
	\end{enumerate}
	Then problem~\eqref{problem_general_constraint} has a unique
	solution \(\bar x\) and a global error bound of order \(1/2\).
	More precisely, there exists \(\mu>0\) such that
	\begin{equation}\label{euclidean_half_error_bound}
		d(x,S)=\|x-\bar x\|
		\leq\sqrt{\frac{2}{\mu}}\,
		\bigl(f(x)-\alpha\bigr)^{1/2}
		\quad\text{for all }x\in C,
	\end{equation}
	where \(\alpha=f(\bar x)\).
	In particular, for every \(\varepsilon\geq0\),
	\[
	S_\varepsilon\subset \mathbb B\left[\bar x;\sqrt{\frac{2\varepsilon}{\mu}}\,\right],
	\]
	where \(S_\varepsilon\) is defined
	by~\eqref{solutionepsilon}.
\end{proposition}

\begin{proof}
	Since \(\rho_F\) is the Euclidean norm, \(F=\mathbb B\) is strictly
	convex. Thus, by Corollary~\ref{cor_unique_strict},
	\(S=\{\bar x\}\). Put
	\[
	I_j=A[\bar x^j],\quad j\in J.
	\]
	As shown in the proof of Theorem~\ref{prop_unique_constrained},
	\[
	A[x^j]=I_j
	\quad\text{for all }x\in C,\ j\in J,
	\]
	and hence
	\begin{equation}\label{euclidean_fixed_allocation}
		f(x)=\sum_{j\in J}L_j(x^j)
		\quad\text{for all }x\in C,
		\quad\text{where }
		L_j(z)=\sum_{i\in I_j}\|z-a^i\|.
	\end{equation}
	Furthermore, \(\{a^i:i\in I_j\}\) is not collinear
	for every \(j\in J\).
	
	Since each \(C^j\) is compact and both \(A\) and \(J\) are
	finite, we can choose \(R>0\) such that
	\[
	A\cup\bigcup_{j\in J}C^j\subset \mathbb B[0;R].
	\]
	For each \(j\in J\), set
	\[
	\nu_j=
	\min_{\substack{z\in \mathbb B[0;R]\\ \|v\|=1}}
	\sum_{i\in I_j}
	\bigl(\|z-a^i\|^2-\langle z-a^i,v\rangle^2\bigr).
	\]
	By continuity and compactness, the minimum is attained.
	Moreover, for every \(z\in \mathbb B[0;R]\), \(v\in\mathbb R^n\)
	with \(\|v\|=1\) and \(i\in I_j\), the Cauchy--Schwarz
	inequality yields
	\[
	\langle z-a^i,v\rangle^2
	\leq \|z-a^i\|^2\|v\|^2
	=\|z-a^i\|^2,
	\]
	and therefore \(\nu_j\geq0\).
	If \(\nu_j=0\), there exist \(z\in \mathbb B[0;R]\) and
	\(v\in\mathbb R^n\) with \(\|v\|=1\) such that
	\[
	\|z-a^i\|^2=\langle z-a^i,v\rangle^2
	\quad\text{for all }i\in I_j.
	\]
	It follows that \(z-a^i=\langle z-a^i,v\rangle v,\)
	and hence
	\[
	a^i\in z+\mathbb Rv
	\quad\text{for all }i\in I_j.
	\]
	This contradicts the noncollinearity of
	\(\{a^i\mid i\in I_j\}\), and so we must have \(\nu_j>0\).
	
	For \(j\in J\) and \(0<\delta\leq1\), define
	\[
	p_{j,\delta}(z)=
	\sum_{i\in I_j}\sqrt{\|z-a^i\|^2+\delta^2},
	\quad z\in\mathbb R^n.
	\]
A direct differentiation gives
	\[
	\nabla p_{j,\delta}(z)
	=
	\sum_{i\in I_j}
	\frac{z-a^i}{\sqrt{\|z-a^i\|^2+\delta^2}}
	\]
	and
	\begin{equation}\label{hessian}
			\nabla^2p_{j,\delta}(z)
		=
		\sum_{i\in I_j}
		\left[
		\frac{\operatorname{Id}_n}
		{\sqrt{\|z-a^i\|^2+\delta^2}}
		-
		\frac{(z-a^i)(z-a^i)^\top}
		{(\|z-a^i\|^2+\delta^2)^{3/2}}
		\right],
	\end{equation}
	where \(\operatorname{Id}_n\) denotes the identity matrix
	on \(\mathbb R^n\).
	Put
	\[
	\mu_j=\frac{\nu_j}{(4R^2+1)^{3/2}}>0.
	\]
	For \(z\in \mathbb B[0;R]\), \(i\in I_j\) and \(0<\delta\leq1\),
	we have
	\[
	\|z-a^i\|\leq\|z\|+\|a^i\|\leq2R
	\quad\text{and}\quad
	\|z-a^i\|^2+\delta^2\leq4R^2+1.
	\]
	Thus, for every \(v\in\mathbb R^n\) with \(\|v\|=1\), it follows from \eqref{hessian} that
\[
\begin{aligned}
	\langle v,\nabla^2p_{j,\delta}(z)v\rangle
	&=
	\sum_{i\in I_j}
	\frac{\|z-a^i\|^2+\delta^2
		-\langle z-a^i,v\rangle^2}
	{(\|z-a^i\|^2+\delta^2)^{3/2}}\\
	&\geq
	\sum_{i\in I_j}
	\frac{\|z-a^i\|^2-\langle z-a^i,v\rangle^2}
	{(\|z-a^i\|^2+\delta^2)^{3/2}}\\
	&\geq
	\frac{1}{(4R^2+1)^{3/2}}
	\sum_{i\in I_j}
	\bigl(\|z-a^i\|^2-\langle z-a^i,v\rangle^2\bigr)\\
	&\geq
	\frac{\nu_j}{(4R^2+1)^{3/2}}
	=\mu_j.
\end{aligned}
\]
This implies that
	\[
	\nabla^2p_{j,\delta}(z)\succeq\mu_j\operatorname{Id}_n
	\quad\text{for all }z\in \mathbb B[0;R],
	\]
	and so the function
	\[
	z\longmapsto p_{j,\delta}(z)-\frac{\mu_j}{2}\|z\|^2
	\]
	is convex on \(\mathbb B[0;R]\). Therefore, for \(u,w\in C^j\)
	and \(t\in[0,1]\), we have
	\[
		p_{j,\delta}((1-t)u+tw)
		\leq(1-t)p_{j,\delta}(u)+tp_{j,\delta}(w)-\frac{\mu_j}{2}t(1-t)\|u-w\|^2.	\]
	Letting \(\delta\downarrow0\), we obtain
	\[
	L_j((1-t)u+tw)
	\leq(1-t)L_j(u)+tL_j(w)
	-\frac{\mu_j}{2}t(1-t)\|u-w\|^2.
	\]
	
	Set \(\mu=\min_{j\in J}\mu_j>0\).
	By~\eqref{euclidean_fixed_allocation}, for every
	\(x\in C\) and \(t\in(0,1)\),
	\[
	\begin{aligned}
		\alpha
		&\leq f((1-t)\bar x+tx)\\
		&=\sum_{j\in J}L_j((1-t)\bar x^j+tx^j)\\
		&\leq(1-t)\alpha+tf(x)
		-\frac{t(1-t)}{2}
		\sum_{j\in J}\mu_j\|x^j-\bar x^j\|^2\\
		&\leq(1-t)\alpha+tf(x)
		-\frac{\mu}{2}t(1-t)\|x-\bar x\|^2.
	\end{aligned}
	\]
	Therefore,
	\[
	f(x)-\alpha
	\geq\frac{\mu}{2}(1-t)\|x-\bar x\|^2.
	\]
	Letting \(t\downarrow0\) yields
	\[
	f(x)-\alpha
	\geq\frac{\mu}{2}\|x-\bar x\|^2.
	\]
	Since \(S=\{\bar x\}\), we conclude that
	\eqref{euclidean_half_error_bound} holds.
	
	Finally, for every \(\varepsilon\geq0\),
	\[
	x\in S_\varepsilon
	\ \Longrightarrow\
	f(x)-\alpha\leq\varepsilon
	\ \Longrightarrow\
	\|x-\bar x\|\leq\sqrt{\frac{2\varepsilon}{\mu}},
	\]
	which completes the proof.
\end{proof}

The polyhedral structure of the gauge and the constraint
sets yields the following sufficient condition for a
global linear error bound.

\begin{proposition}\label{prop_polyhedral_error_bound}
	Consider problem~\eqref{problem_general_constraint}.
	Assume that \(F\) is a polytope with
	\(0\in\operatorname{int}F\), and that \(C^j\) is a
	nonempty polytope for every \(j\in J\).
	Then there exists \(\kappa>0\) such that
	\begin{equation}\label{polyhedral_linear_error_bound}
		d(x,S)\leq\kappa\bigl(f(x)-\alpha\bigr)
		\quad\text{for all }x\in C.
	\end{equation}
	In particular, for every \(\varepsilon\geq0\),
	\[
	S_\varepsilon
	\subset\{x\in C\mid d(x,S)\leq\kappa\varepsilon\},
	\]
	and hence
	\[
	\sup_{x\in S_\varepsilon}d(x,S)
	\leq\kappa\varepsilon.
	\]
\end{proposition}

\begin{proof}
	By Theorem~\ref{thm_existence_product_closed},
	the solution set \(S\) is nonempty.
	Since \(F\) is a polytope and \(0\in\operatorname{int}F\),
	there exist \(v^1,\ldots,v^N\in\mathbb R^n\) such that
	\[
	F=\{u\in\mathbb R^n\mid
	\langle v^s,u\rangle\leq1,\ s=1,\ldots,N\}.
	\]
	Consequently, for every \(u\in\mathbb R^n\),
	\[
	\begin{aligned}
		\rho_F(u)
		&=\inf\{t>0\mid u\in tF\}\\
		&=\inf\{t>0\mid
		\langle v^s,u\rangle\leq t,\ s=1,\ldots,N\}\\
		&=\max_{1\leq s\leq N}\langle v^s,u\rangle.
	\end{aligned}
	\]
	Thus
	\[
	f(x)=
	\sum_{i\in I}\min_{j\in J}
	\max_{1\leq s\leq N}
	\langle v^s,x^j-a^i\rangle
	\]
	is a continuous piecewise affine function.
	
	Since \(f\) is piecewise affine, it is affine on each
	member of a finite polyhedral covering of
	\(\mathbb R^{nk}\). Intersecting these polyhedra with
	the polytope \(C\) and discarding empty intersections,
	we obtain nonempty polytopes \(P_1,\ldots,P_L\subset C\)
	and affine functions \(l_1,\ldots,l_L\) such that
	\[
	C=\bigcup_{\ell=1}^L P_\ell,
	\qquad
	f(x)=l_\ell(x)
	\quad\text{for all }x\in P_\ell.
	\]
	
	If \(S=C\), then
	\eqref{polyhedral_linear_error_bound} holds
	with any \(\kappa>0\).
	Assume that \(S\neq C\), and put
	\[
	D=\operatorname{diam}C>0,
	\qquad
	\alpha_\ell=\min_{x\in P_\ell}l_\ell(x),
	\quad \ell=1,\ldots,L.
	\]
	Then \(\alpha_\ell\geq\alpha\) for every \(\ell\).
	
	Fix \(\ell\in\{1,\ldots,L\}\).
	If \(\alpha_\ell=\alpha\), define
	\[
	S_\ell=
	\{x\in P_\ell\mid l_\ell(x)\leq\alpha\}.
	\]
	Then \(S_\ell\neq\emptyset\) and \(S_\ell\subset S\).
	Write
	\[
	P_\ell=\{x\in\mathbb R^{nk}\mid A_\ell x\leq b_\ell\},
	\qquad
	l_\ell(x)=\langle a_\ell,x\rangle+\beta_\ell.
	\]
	Hence
	\[
	S_\ell=
	\left\{
	x\in\mathbb R^{nk}\ \middle|\
	A_\ell x\leq b_\ell,\
	\langle a_\ell,x\rangle\leq\alpha-\beta_\ell
	\right\}.
	\]
	By Hoffman's error bound~\cite{Hoffman1952},
	there exists \(H_\ell>0\) such that
	\[
	d(x,S_\ell)
	\leq H_\ell
	\left\|
	\begin{pmatrix}
		(A_\ell x-b_\ell)_+\\
		(l_\ell(x)-\alpha)_+
	\end{pmatrix}
	\right\|
	\quad\text{for all }x\in\mathbb R^{nk},
	\]
	where the positive part is taken componentwise.
	For every \(x\in P_\ell\), we have
	\[
	(A_\ell x-b_\ell)_+=0,
	\qquad
	(l_\ell(x)-\alpha)_+=f(x)-\alpha.
	\]
	Therefore,
	\[
	d(x,S)
	\leq d(x,S_\ell)
	\leq H_\ell\bigl(f(x)-\alpha\bigr)
	\quad\text{for all }x\in P_\ell.
	\]
	Set \(\kappa_\ell=H_\ell\).
	
	If \(\alpha_\ell>\alpha\), set
	\[
	\kappa_\ell=\frac{D}{\alpha_\ell-\alpha}>0.
	\]
	Since \(S\neq\emptyset\) and \(S\subset C\),
	for every \(x\in P_\ell\), we have
	\[
	d(x,S)
	\leq D
	=\kappa_\ell(\alpha_\ell-\alpha)
	\leq\kappa_\ell\bigl(f(x)-\alpha\bigr).
	\]
	
	Set
	\[
	\kappa=\max_{1\leq\ell\leq L}\kappa_\ell>0.
	\]
	Since \(C=\bigcup_{\ell=1}^L P_\ell\),
	\eqref{polyhedral_linear_error_bound} follows.
	
	Finally, for every \(\varepsilon\geq0\),
	\[
	x\in S_\varepsilon
	\ \Longrightarrow\
	d(x,S)\leq\kappa\bigl(f(x)-\alpha\bigr)
	\leq\kappa\varepsilon,
	\]
	which completes the proof.
\end{proof}

\begin{remark}
	The results of this section have a natural algorithmic
	interpretation. Metric well-setness ensures that any
	feasible minimizing sequence approaches the solution set,
	while Tykhonov well-posedness yields convergence to the
	unique solution. Moreover, if the problem has a global
	error bound of order \(\gamma\in(0,1]\) with constant
	\(\kappa>0\), then any sequence \(\{x_r\}\subset C\)
	satisfies
	\[
	d(x_r,S)\leq\kappa\bigl(f(x_r)-\alpha\bigr)^\gamma.
	\]
	In particular, for any sequence \(\{\varepsilon_r\}\)
	of nonnegative numbers,
	\[
	f(x_r)-\alpha\leq\varepsilon_r
	\quad\Longrightarrow\quad
	d(x_r,S)\leq\kappa\varepsilon_r^\gamma.
	\]
	Thus an error bound transfers estimates for the objective
	gap into quantitative estimates for the distance to the
	solution set.
\end{remark}

\section{Toland--Singer duality} \label{sect4}

In this section, we derive an explicit Toland--Singer dual formulation for problem
\eqref{problem_general_constraint}. 

For a function \(\varphi:\mathbb R^d\to\mathbb R\cup\{\infty\}\), we denote its domain by
\[
\operatorname{dom}\varphi
=
\{x\in\mathbb R^d\mid \varphi(x)<\infty\}.
\]
The Fenchel conjugate of
$\varphi$
is defined by
\[
\varphi^*(\xi)
=
\sup_{x\in\mathbb R^d}
\{\langle\xi,x\rangle-\varphi(x)\}.
\]
Given a nonempty subset $\Omega$ of $\mathbb R^d$, the support function associated with $\Omega$
is defined by
$$\sigma_\Omega(v) = \sup\{\langle v,x\rangle\mid x\in \Omega\},\quad v\in \mathbb{R}^d.$$

Throughout this section, we assume in
addition that \(C\) is convex. This is equivalent to assuming that each \(C^j\), \(j\in J\), is convex. Thus
each \(C^j\) is a nonempty closed convex subset of \(\mathbb R^n\).

As shown in Subsection~3.2 of \cite{LNTV}, the objective function \(f\) in problem \eqref{problem_general_constraint}
is a DC function (Difference-of-Convex function). More specifically,
\begin{equation}\label{decomposition}
	f(x)=g(x)-h(x),
\end{equation}
where
\begin{equation}\label{keyg}
	g(x)=\sum_{i\in I}\sum_{j\in J}\rho_F(x^j-a^i)=\sum_{j\in J}\sum_{i\in I}\rho_F(x^j-a^i)
\end{equation}
and
\begin{equation}\label{keyh}
	h(x)=
	\sum_{i\in I}
	\max_{p\in J}
	\sum_{\ell\in J,\ \ell\ne p}
	\rho_F(x^\ell-a^i).
\end{equation}

Thus, the constrained problem \eqref{problem_general_constraint} can be
written as
\begin{equation}\label{P_constrained_TS}
	(P_C)\quad
	\inf_{x\in\mathbb R^{nk}}\{g_C(x)-h(x)\},
\end{equation}
where
\begin{equation}\label{keygC}
g_C(x)=g(x)+\delta_C(x),
\end{equation}
and \(\delta_C\) is the indicator function of \(C\), defined by
\[
\delta_C(x)=
\begin{cases}
	0 &\text{if } x\in C,\\
	\infty &\text{if } x\notin C.
\end{cases}
\]
Note that the Fenchel conjugate of the indicator function \(\delta_\Omega\) is the support
function of \(\Omega\), see \cite[Example~11.4]{RockafellarWets1998}, that is,
\begin{equation}\label{indicatesupport}
	\delta_\Omega^*=\sigma_\Omega.
\end{equation}
Since \(C\) is nonempty, closed and convex, the indicator function
\(\delta_C\) is proper, lower semicontinuous and convex. Since \(g\) is finite,
continuous and convex on \(\mathbb R^{nk}\), it follows that
\(g_C=g+\delta_C\) is proper, lower semicontinuous and convex. Moreover, \(h\)
is finite, continuous and convex on \(\mathbb R^{nk}\).

The Toland--Singer dual problem associated with \((P_C)\) is
\begin{equation}\label{DTS_constrained}
	(D_{TS}^C)\quad
	\inf_{\xi\in\mathbb R^{nk}}
	\{h^*(\xi)-g_C^*(\xi)\},
\end{equation}
where the dual objective is defined to be $\infty$
outside $\operatorname{dom}h^*$.
Indeed, since $g_C\ge h+\alpha$, where $\alpha$ is defined by \eqref{giatritoiuu}, we have
\[
g_C^*(\xi)\le h^*(\xi)-\alpha,
\]
so both conjugates are finite on
$\operatorname{dom}h^*$.
By the Toland--Singer duality theorem
\cite[Section~3.1]{Toland1978}
(see also \cite[Theorem~2']{Toland1979} and
\cite[Corollary~1]{Singer1979}),
there is no duality gap between \((P_C)\) and \((D_{TS}^C)\), namely,
\begin{equation}\label{TS_no_gap_constrained}
	\inf_{x\in\mathbb R^{nk}}\{g_C(x)-h(x)\}
	=
	\inf_{\xi\in\mathbb R^{nk}}\{h^*(\xi)-g_C^*(\xi)\}.
\end{equation}

We denote the solution sets of \((P_C)\) and \((D_{TS}^C)\) by
\(\operatorname{Sol}(P_C)\) and \(\operatorname{Sol}(D_{TS}^C)\), respectively. Clearly, \(\operatorname{Sol}(P_C)=S\).

To prove the main result of this section, we first establish several auxiliary lemmas.

\begin{lemma}\label{prop_gC_conjugate}
	For every \(\xi=(\xi^1,\ldots,\xi^k)\in\mathbb R^{nk}\), one has
	\[
	g_C^*(\xi)
	=
	\sum_{j\in J}
	\inf
	\left\{
	\sum_{i\in I}\langle u_i^j,a^i\rangle
	+
	\sigma_{C^j}(w^j)
	\;\middle|\;
	u_i^j\in F^\circ,\ 
	w^j\in\mathbb R^n,\ 
	\sum_{i\in I}u_i^j+w^j=\xi^j
	\right\}.
	\]
\end{lemma}
\begin{proof}
	For each \(j\in J\), define
	\[
	g_j(z)=\sum_{i\in I}\rho_F(z-a^i),\quad z\in\mathbb R^n.
	\]
	Since \(C=C^1\times\cdots\times C^k\), it follows from \eqref{keyg} and \eqref{keygC} that
	\[
	g_C(x)=\sum_{j\in J}\big[g_j(x^j)+\delta_{C^j}(x^j)\big].
	\]
	Hence, using the separable structure with respect to the variables
	\(x^1,\ldots,x^k\), we obtain
	\begin{equation}\label{eq:gC_sep_conj}
		\begin{aligned}
			g_C^*(\xi)
			&=
			\sup_{x\in\mathbb R^{nk}}
			\sum_{j\in J}
			\left[
			\langle \xi^j,x^j\rangle
			-g_j(x^j)-\delta_{C^j}(x^j)
			\right] \\
			&=
			\sum_{j\in J}
			\sup_{x^j\in\mathbb R^n}
			\left[
			\langle \xi^j,x^j\rangle
			-g_j(x^j)-\delta_{C^j}(x^j)
			\right] \\
			&=
			\sum_{j\in J}(g_j+\delta_{C^j})^*(\xi^j).
		\end{aligned}
	\end{equation}
	
	For each \(j\in J\), since \(\operatorname{dom} g_j=\mathbb R^n\) and
	\(C^j\) is nonempty and convex, it follows from \cite[Theorem~16.4]{r} and \eqref{indicatesupport} that
	\begin{equation}\label{eq:gj_indicator_conj}
		(g_j+\delta_{C^j})^*(\xi^j)
		=
		\inf_{\eta^j+w^j=\xi^j}
		\{g_j^*(\eta^j)+\sigma_{C^j}(w^j)\}.
	\end{equation}
	
	Moreover, it follows from \cite[Lemma~6.16]{mordukhovich2023easy} and
	\cite[Theorem~13.2]{r} that
	\[
	\rho_F^*=\delta_{F^\circ}.
	\]
	Therefore, for each \(i\in I\),
	\[
	\begin{aligned}
		\big(\rho_F(\cdot-a^i)\big)^*(u)
		&=
		\sup_{z\in\mathbb R^n}
		\left\{
		\langle u,z\rangle-\rho_F(z-a^i)
		\right\} \\
		&=
		\langle u,a^i\rangle
		+
		\sup_{v\in\mathbb R^n}
		\left\{
		\langle u,v\rangle-\rho_F(v)
		\right\} \\
		&=
		\langle u,a^i\rangle+\rho_F^*(u) \\
		&=
		\langle u,a^i\rangle+\delta_{F^\circ}(u).
	\end{aligned}
	\]
	
	Since
	\[
	\operatorname{dom}\rho_F(\cdot-a^i)=\mathbb R^n
	\quad\text{for every }i\in I,
	\]
	the relative interiors of these domains have a nonempty intersection.
	Hence, another application of \cite[Theorem~16.4]{r} gives
	\begin{equation}\label{eq:gj_conj}
		g_j^*(\eta^j)=
		\inf
		\left\{
		\sum_{i\in I}\langle u_i^j,a^i\rangle
		\;\middle|\;
		u_i^j\in F^\circ,\ 
		\sum_{i\in I}u_i^j=\eta^j
		\right\}.
	\end{equation}
	
	Combining \eqref{eq:gC_sep_conj}, \eqref{eq:gj_indicator_conj}, and
	\eqref{eq:gj_conj} yields the desired representation of \(g_C^*\).
\end{proof}

\begin{lemma}\label{prop_h_conjugate}
	For each \(i\in I\), define
	\[
	h_i(x)=
	\max_{s\in J}\sum_{\ell\in J,\ \ell\ne s}
	\rho_F(x^\ell-a^i),
	\quad x=(x^1,\ldots,x^k)\in\mathbb R^{nk}.
	\]
	Then, for every \(\xi\in\mathbb R^{nk}\), one has
	\[
	h^*(\xi)
	=
	\inf
	\left\{
	\sum_{i\in I}h_i^*(\xi_i)
	\;\middle|\;
	\xi_i\in\mathbb R^{nk},\
	\sum_{i\in I}\xi_i=\xi
	\right\}.
	\]
	Moreover, for each \(i\in I\) and
	\(\zeta=(\zeta^1,\ldots,\zeta^k)\in\mathbb R^{nk}\),
	\begin{equation}\label{hi*}
		h_i^*(\zeta)
		=
		\inf	\left\{
		\sum_{s\in J}\sum_{\ell\in J,\ \ell\ne s}
		\langle\zeta_s^\ell,a^i\rangle
		\;\middle|\;
		\begin{array}{l}
			\lambda_s\ge0,\quad
			\displaystyle\sum_{s\in J}\lambda_s=1,\\[1mm]
			\zeta_s=(\zeta_s^1,\ldots,\zeta_s^k)\in\mathbb R^{nk},\quad
			\displaystyle\sum_{s\in J}\zeta_s=\zeta,\\[1mm]
			\zeta_s^s=0,\quad
			\zeta_s^\ell\in\lambda_sF^\circ
			\text{ for all }\ell\in J,\ \ell\ne s
		\end{array}
		\right\},
	\end{equation}
	where 
	\(0F^\circ=\{0\}\).
\end{lemma}

\begin{proof}
	Since \(h=\sum_{i\in I}h_i\) and each \(h_i\) is finite on
\(\mathbb R^{nk}\), the qualification condition in
\cite[Theorem~16.4]{r} is satisfied. By this theorem, we have
	\[
	h^*(\xi)
	=
	\inf
	\left\{
	\sum_{i\in I}h_i^*(\xi_i)
	\;\middle|\;
	\xi_i\in\mathbb R^{nk},\
	\sum_{i\in I}\xi_i=\xi
	\right\}.
	\]
	
	Fix \(i\in I\) and set \(b_i=(a^i,\ldots,a^i)\).
	For each \(s\in J\), define
	\[
	D_s=
	\left\{
	v=(v^1,\ldots,v^k)\in\mathbb R^{nk}
	\;\middle|\;
	v^s=0,\quad
	v^\ell\in F^\circ
	\text{ for all }\ell\in J,\ \ell\ne s
	\right\},
	\]
	and let
	\[
	K=\operatorname{co}\left(\bigcup_{s\in J}D_s\right).
	\]
	Each \(D_s\) is nonempty, compact and convex. Since \(J\) is finite, it follows from
	 \cite[Theorem~17.2]{r} that \(K\) is also nonempty, compact and convex.
	Using \(\rho_F=\sigma_{F^\circ}\) (see, e.g., \cite[Lemma 6.16]{mordukhovich2023easy}), we obtain
	\[
	\begin{aligned}
		h_i(x) 
		&=
		\max_{s\in J}
		\sum_{\ell\in J,\ \ell\ne s}
		\sigma_{F^\circ}(x^\ell-a^i)\\
		&=
		\max_{s\in J}\sigma_{D_s}(x-b_i)\\
		&=
		\sigma_K(x-b_i),
	\end{aligned}
	\]
	where the last equality follows from
	\cite[Corollary~16.5.1]{r}.
	Therefore,
	\[
	\begin{aligned}
		h_i^*(\zeta)
		&=
		\sup_{x\in\mathbb R^{nk}}
		\left\{
		\langle\zeta,x\rangle-\sigma_K(x-b_i)
		\right\}\\
		&=
		\langle\zeta,b_i\rangle+\sigma_K^*(\zeta)\\
		&=
		\langle\zeta,b_i\rangle+\delta_K(\zeta),
	\end{aligned}
	\]	
	where the second equality follows by setting \(u=x-b_i\),
	and the last equality follows from \cite[Theorem~13.2]{r}.
	Since each \(D_s\) is nonempty and convex, it follows from
	\cite[Theorem~3.3]{r} that
	\[
	K=
	\left\{
	\sum_{s\in J}\lambda_s v_s
	\;\middle|\;
	\lambda_s\ge0,\quad
	\sum_{s\in J}\lambda_s=1,\quad
	v_s\in D_s
	\right\}.
	\]
	Thus \(\zeta\in K\) if and only if there exist
	\(\lambda_s\ge0\) and
	\(\zeta_s=(\zeta_s^1,\ldots,\zeta_s^k)\in\mathbb R^{nk}\)
	such that
	\[
	\sum_{s\in J}\lambda_s=1,\quad
	\sum_{s\in J}\zeta_s=\zeta,\quad
	\zeta_s^s=0,\quad
	\zeta_s^\ell\in\lambda_sF^\circ
	\quad(\ell\ne s).
	\]
	Indeed, one may take \(\zeta_s=\lambda_s v_s\).
	Conversely, when \(\lambda_s>0\), set
	\(v_s=\zeta_s/\lambda_s\in D_s\).
	When \(\lambda_s=0\), the convention \(0F^\circ=\{0\}\)
	implies \(\zeta_s=0\), and one may take \(v_s=0\in D_s\).
	For every such representation,
	\[
	\begin{aligned}
		\sum_{s\in J}\sum_{\ell\in J,\ \ell\ne s}
		\langle\zeta_s^\ell,a^i\rangle
		&=
		\sum_{s\in J}\langle\zeta_s,b_i\rangle\\
		&=
		\langle\zeta,b_i\rangle.
	\end{aligned}
	\]
	Hence, if \(\zeta\in K\), the feasible set in
	\eqref{hi*} is nonempty and every feasible choice has
	objective value \(\langle\zeta,b_i\rangle=h_i^*(\zeta)\).
	If \(\zeta\notin K\), that feasible set is empty and
	both sides of \eqref{hi*} equal \(\infty\), with the
	convention \(\inf\emptyset=\infty\).
	This proves \eqref{hi*}.
\end{proof}

 Since \(C^j\) is convex in this section, \(N(C^j;x^j)\) denotes the convex
normal cone to \(C^j\) at \(x^j\in C^j\), that is,
\[
N(C^j;x^j)=
\{v\in\mathbb R^n\mid
\langle v,z-x^j\rangle\le 0\ \text{for all }z\in C^j\}.
\]

For each $i\in I$ and $s\in J$, define
\begin{equation}\label{qis}
	q_{i,s}(x)
	=\sum_{\ell\in J,\ \ell\ne s}\rho_F(x^\ell-a^i).
\end{equation}

For \(x\in\mathbb R^{nk}\), define
\begin{equation}\label{active_qis}
	\mathcal A_i(x)
	=
	\operatorname*{argmax}_{s\in J}q_{i,s}(x),\quad{i\in I}.
\end{equation}

\begin{lemma}\label{prop_subdiff_gC_h}
	For \(x\in C\), one has
	\[
	\partial g_C(x)
	=
	\left\{
	\xi=(\xi^1,\ldots,\xi^k)\;\middle|\;
	\xi^j\in
	\sum_{i\in I}\partial\rho_F(x^j-a^i)+N(C^j;x^j),
	\ j\in J
	\right\}.
	\]
	Moreover, for every \(x\in\mathbb R^{nk}\),
	\[
	\partial h(x)
	=
	\sum_{i\in I}
	\operatorname{co}
	\left(
	\bigcup_{s\in\mathcal A_i(x)}
	\partial q_{i,s}(x)
	\right).
	\]
	Consequently, for every \(\xi\in\mathbb R^{nk}\),
	\[
	\partial g_C^*(\xi)
	=
	\left\{
	x\in C\;\middle|\;
	\xi^j\in
	\sum_{i\in I}\partial\rho_F(x^j-a^i)+N(C^j;x^j),
	\ j\in J
	\right\}
	\]
	and
	\[
	\partial h^*(\xi)
	=
	\left\{
	x\in\mathbb R^{nk}\;\middle|\;
	\xi\in
	\sum_{i\in I}
	\operatorname{co}
	\left(
	\bigcup_{s\in\mathcal A_i(x)}
	\partial q_{i,s}(x)
	\right)
	\right\}.
	\]
\end{lemma}

\begin{proof}
	Let \(x\in C\). For each \(j\in J\), by
	\cite[Corollary~3.21{\rm (iii)} and Example~3.7]{mordukhovich2023easy},
	we have
		\[
	\partial\left(
	\sum_{i\in I}\rho_F(\cdot-a^i)+\delta_{C^j}
	\right)(x^j)
	=
	\sum_{i\in I}\partial\rho_F(x^j-a^i)
	+
	N(C^j;x^j).
	\]
	Since
	\[
	g_C(x)
	=
	\sum_{j\in J}
	\left[
	\sum_{i\in I}\rho_F(x^j-a^i)+\delta_{C^j}(x^j)
	\right],
	\]
	it follows from the separable subdifferential formula
	\cite[Proposition~16.9]{Bauschke} that
	\[
	\partial g_C(x)
	=
	\prod_{j\in J}
	\left[
	\sum_{i\in I}\partial\rho_F(x^j-a^i)
	+
	N(C^j;x^j)
	\right],
	\]
	which gives the first formula.
	
	For \(h\), since
	\[
	h_i(x)=\max_{s\in J}q_{i,s}(x),
	\]
	the maximum rule
	\cite[Theorem~3.27]{mordukhovich2023easy} gives
	\[
	\partial h_i(x)
	=
	\operatorname{co}
	\left(
	\bigcup_{s\in\mathcal A_i(x)}
	\partial q_{i,s}(x)
	\right).
	\]
	Thus, by the separable subdifferential formula
	\cite[Proposition~16.9]{Bauschke},
	\[
	\partial q_{i,s}(x)
	=
	\left\{
	v=(v^1,\ldots,v^k)\in\mathbb R^{nk}
	\;\middle|\;
	v^s=0,\quad
	v^\ell\in\partial\rho_F(x^\ell-a^i)
	\text{ for all }\ell\in J,\ \ell\ne s
	\right\}.
	\]
	Since \(h=\sum_{i\in I}h_i\), the convex subdifferential sum rule
	\cite[Corollary~3.21{\rm (iii)}]{mordukhovich2023easy} gives
	\[
	\partial h(x)
	=
	\sum_{i\in I}\partial h_i(x).
	\]
	Combining this with the formula for \(\partial h_i(x)\), we obtain
	\[
	\partial h(x)
	=
	\sum_{i\in I}
	\operatorname{co}
	\left(
	\bigcup_{s\in\mathcal A_i(x)}
	\partial q_{i,s}(x)
	\right),
	\]
	which is the second formula.

	Finally, since \(g_C\) and \(h\) are proper lower semicontinuous convex
	functions, it follows from the conjugate subdifferential relation
	\cite[Theorem~23.5]{r} that
	\[
	x\in\partial\varphi^*(\xi)
	\quad\Longleftrightarrow\quad
	\xi\in\partial\varphi(x).
	\]
	Applying this relation to \(\varphi=g_C\) and \(\varphi=h\) yields the
	formulas for \(\partial g_C^*\) and \(\partial h^*\).
\end{proof}

We are now ready to derive an explicit representation of the dual problem together with primal-dual optimality relations.

\begin{theorem}
	\label{thm_TS_primal_dual_relation}
	The dual problem \((D_{TS}^C)\) admits the following explicit representation:
	\begin{equation}\label{explicit_dual_TS}
		(D_{TS}^{\prime C})\quad
		\inf_{\xi\in\mathbb R^{nk}}
		\{H(\xi)-G_C(\xi)\},
	\end{equation}
	where the dual objective is defined to be \(\infty\)
	outside \(\operatorname{dom}H\),
	\[
	G_C(\xi)
	=
	\sum_{j\in J}
	\inf
	\left\{
	\sum_{i\in I}\langle u_i^j,a^i\rangle
	+\sigma_{C^j}(w^j)
	\;\middle|\;
	\begin{array}{l}
		u_i^j\in F^\circ,\quad i\in I,\\[1mm]
		w^j\in\mathbb R^n,\quad
		\displaystyle\sum_{i\in I}u_i^j+w^j=\xi^j
	\end{array}
	\right\}
	\]
	and
	\[
	H(\xi)
	=
	\inf
	\left\{
	\sum_{i\in I}H_i(\xi_i)
	\;\middle|\;
	\xi_i\in\mathbb R^{nk},\quad
	\sum_{i\in I}\xi_i=\xi
	\right\},
	\]
	with
	\[
	H_i(\zeta)
	=
	\inf
	\left\{
	\sum_{s\in J}\sum_{\ell\in J,\ \ell\ne s}
	\langle\zeta_s^\ell,a^i\rangle
	\;\middle|\;
	\begin{array}{l}
		\lambda_s\ge0,\quad
		\displaystyle\sum_{s\in J}\lambda_s=1,\\[1mm]
		\zeta_s=(\zeta_s^1,\ldots,\zeta_s^k)\in\mathbb R^{nk},\quad
		\displaystyle\sum_{s\in J}\zeta_s=\zeta,\\[1mm]
		\zeta_s^s=0,\quad
		\zeta_s^\ell\in\lambda_sF^\circ
		\text{ for all }\ell\in J,\ \ell\ne s
	\end{array}
	\right\},
	\quad i\in I.
	\]
	
	Moreover,
	\begin{equation}\label{dual_to_primal_explicit}
		\operatorname{Sol}(P_C)
		=
		\bigcup_{\xi\in\operatorname{Sol}(D_{TS}^{\prime C})}
		\left\{
		x\in C\;\middle|\;
		\xi^j\in
		\sum_{i\in I}\partial\rho_F(x^j-a^i)
		+N(C^j;x^j),
		\ j\in J
		\right\}.
	\end{equation}
	
	Finally, if \(\bar x\in\operatorname{Sol}(P_C)\), then
	\begin{equation}\label{primal_to_dual_explicit}
		\sum_{i\in I}
		\operatorname{co}
		\left(
		\bigcup_{s\in\mathcal A_i(\bar x)}
		\partial q_{i,s}(\bar x)
		\right)
		\subset
		\operatorname{Sol}(D_{TS}^{\prime C}).
	\end{equation}
\end{theorem}

\begin{proof}
	By Lemmas~\ref{prop_gC_conjugate} and \ref{prop_h_conjugate}, we have
	\[
	g_C^*(\xi)=G_C(\xi)
	\quad\text{and}\quad
	h^*(\xi)=H(\xi).
	\]
	It follows from \eqref{DTS_constrained} that the dual problem
	\((D_{TS}^C)\) is equivalent to \((D_{TS}^{\prime C})\) in
	\eqref{explicit_dual_TS}.
	
	We first prove \eqref{dual_to_primal_explicit}. 
	Since \(h\) is finite, continuous and convex on
	\(\mathbb R^{nk}\), it is subdifferentiable on
	\(\operatorname{Sol}(P_C)\).
	 Hence, by
	\cite[Theorem~2.1{\rm (3)}]{TaoBernoussi1988},
	\begin{equation}\label{TS_dual_to_primal_equal}
		\operatorname{Sol}(P_C)
		=
		\bigcup_{\xi\in\operatorname{Sol}(D_{TS}^C)}
		\partial g_C^*(\xi).
	\end{equation}
	Since \(g_C\) is proper, lower semicontinuous and convex,
	we have
	\[
	x\in\partial g_C^*(\xi)
	\quad\Longleftrightarrow\quad
	\xi\in\partial g_C(x).
	\]
	Hence, by Lemma~\ref{prop_subdiff_gC_h},
		\begin{equation}\label{partial_gCstar_xi}
		\partial g_C^*(\xi)
		=
		\left\{
		x\in C\;\middle|\;
		\xi^j\in
		\sum_{i\in I}\partial\rho_F(x^j-a^i)
		+N(C^j;x^j),
		\ j\in J
		\right\}.
	\end{equation}
	Since \((D_{TS}^C)\) and \((D_{TS}^{\prime C})\) have the same solution
	set, it follows from \eqref{TS_dual_to_primal_equal} and
	\eqref{partial_gCstar_xi} that the equality~\eqref{dual_to_primal_explicit} holds.
	
	Next, take any \(\bar x\in\operatorname{Sol}(P_C)\). By
	Lemma~\ref{prop_subdiff_gC_h},
	\begin{equation}\label{partial_h_xbar}
		\partial h(\bar x)
		=
		\sum_{i\in I}
		\operatorname{co}
		\left(
		\bigcup_{s\in\mathcal A_i(\bar x)}
		\partial q_{i,s}(\bar x)
		\right).
	\end{equation}
	Note that, by \eqref{qis},
	\[
	q_{i,s}(x)
	=
	\sum_{\ell\in J,\ \ell\ne s}\rho_F(x^\ell-a^i),
	\quad i\in I,\ s\in J.
	\]
	Since \(\bar x\in\operatorname{Sol}(P_C)\), it follows from
	\cite[Theorem~2.1{\rm (4)}]{TaoBernoussi1988} that
	\begin{equation}\label{TS_primal_to_dual}
		\partial h(\bar x)
		\subset
		\operatorname{Sol}(D_{TS}^C).
	\end{equation}
	Since \((D_{TS}^C)\) and \((D_{TS}^{\prime C})\) have the same solution
	set, it follows from \eqref{partial_h_xbar} and
	\eqref{TS_primal_to_dual} that the inclusion
	\eqref{primal_to_dual_explicit} holds, which thus completes the proof.
\end{proof}

\begin{remark}
	Theorem~\ref{thm_TS_primal_dual_relation} provides an explicit connection
	between the primal and dual solution sets. In particular, a primal optimal
	solution generates dual optimal solutions through the subdifferential of
	\(h\), while a dual optimal solution yields primal optimal solutions through
	the subdifferential of \(g_C^*\), whenever the latter is nonempty. These
	explicit primal-dual relations also provide a natural basis for the
	primal-dual proximal descent algorithm developed in
	Section~\ref{Sect5}.
\end{remark}

\section{Algorithms}\label{Sect5}
Throughout this section, each component constraint set
\(C^j\) is assumed to be nonempty and closed.
The component minimization problems in the theoretical
analysis are solved exactly.
We first describe a constrained alternating
location--allocation method and establish boundedness
of its iterates and its descent property.
Under convex component constraints, we also establish
DC criticality of every accumulation point.

\subsection{Constrained alternating location--allocation algorithm}

We adapt the alternate location and allocation method of
Cooper \cite[Section~IV.D]{Cooper1964} to the present problem
with Minkowski gauges and product-form constraints.
For a related ADMM-based approach to constrained multi-source
Weber problems in $\mathbb R^2$, we refer the reader to
Jiang et al.~\cite{JiangEtAl2020}.

Let $x_r\in C$ be the current iterate. For each $i\in I$,
choose the smallest index attaining the minimum:
\begin{equation}\label{Lloyd_assignment}
	s_{r,i}
	=
	\min\operatorname*{argmin}_{j\in J}
	\rho_F(x_r^j-a^i).
\end{equation}
Define
\begin{equation}\label{Lloyd_groups}
	I_{r,j}
	=
	\{i\in I\mid s_{r,i}=j\},
	\quad j\in J.
\end{equation}
For each $j\in J$ such that $I_{r,j}\neq\emptyset$,
compute
\begin{equation}\label{Lloyd_component}
	x_{r+1}^j\in
	\operatorname*{argmin}_{z\in C^j}
	\left\{
	\sum_{i\in I_{r,j}}\rho_F(z-a^i)
	\right\}.
\end{equation}
If $I_{r,j}=\emptyset$, set $x_{r+1}^j=x_r^j$.

\begin{remark}
	If $|I_{r,j}|\geq2$, the existence of a solution to
	\eqref{Lloyd_component} follows from
	Theorem~\ref{thm_existence_product_closed}, applied to
	the corresponding single-center problem.
	If $I_{r,j}=\{i\}$, existence follows from the continuity
	and coercivity of $\rho_F(\cdot-a^i)$ on the nonempty
	closed set $C^j$. 
Furthermore, problem~\eqref{Lloyd_component} is a special case of the
constrained generalized Fermat--Torricelli problem studied
in \cite{NamAnRectorSun2014}, where the authors develop
smoothing and subgradient methods for its numerical solution.
\end{remark}

The resulting procedure is summarized below.

\begin{algorithm}[H]
	\caption{Constrained alternating location--allocation algorithm}
	\label{alg_constrained_Lloyd}
	\begin{algorithmic}[1]
		\STATE Choose $x_0\in C$, a tolerance $\varepsilon>0$
		and set $r=0$.
		\STATE For each $i\in I$, compute $s_{r,i}$ by
		\eqref{Lloyd_assignment}.
		\STATE Form the groups $I_{r,j}$, $j\in J$, by
		\eqref{Lloyd_groups}.
		\STATE For each $j\in J$ with $I_{r,j}\neq\emptyset$,
		compute $x_{r+1}^j$ from \eqref{Lloyd_component};
		otherwise, set $x_{r+1}^j=x_r^j$.
		\IF{$\|x_{r+1}-x_r\|\leq\varepsilon$}
		\STATE Return $x_{r+1}$ and stop.
		\ELSE
		\STATE Set $r=r+1$ and return to Step 2.
		\ENDIF
	\end{algorithmic}
\end{algorithm}

\begin{proposition}\label{prop_Lloyd_descent}
	Assume that the component problems in
	\eqref{Lloyd_component} are solved exactly.
	Then the sequence \(\{x_r\}\) generated by
	Algorithm~\ref{alg_constrained_Lloyd}, without the stopping
	criterion, is bounded and satisfies
	\[
	f(x_{r+1})\leq f(x_r)
	\quad\text{for all }r\geq0.
	\]
	Consequently, \(\{f(x_r)\}\) converges to some
	\(\beta\geq\alpha\), and \(\{x_r\}\) has an
	accumulation point.
	If, in addition, \(C^j\) is convex for every \(j\in J\),
	then every accumulation point \(\bar x\) satisfies
	\[
	\partial g_C(\bar x)\cap\partial h(\bar x)
	\neq\emptyset.
	\]
\end{proposition}	
	\begin{proof}
		For each \(r\geq0\), define
		\[
		Q_r(x)
		=
		\sum_{j\in J}
		\sum_{i\in I_{r,j}}\rho_F(x^j-a^i),
		\quad x\in C.
		\]
		By~\eqref{Lloyd_assignment}, we have
		\[
		Q_r(x_r)
		=
		\sum_{i\in I}\min_{j\in J}\rho_F(x_r^j-a^i)
		=
		f(x_r).
		\]
		Moreover, for every \(x\in C\),
		\[
		f(x)
		=
		\sum_{i\in I}\min_{j\in J}\rho_F(x^j-a^i)
		\leq Q_r(x).
		\]
		By~\eqref{Lloyd_component} and the rule for empty
		groups, we obtain
		\[
		Q_r(x_{r+1})=\min_{x\in C}Q_r(x)\leq Q_r(x_r).
		\]
		Therefore,
		\[
		f(x_{r+1})
		\leq Q_r(x_{r+1})
		\leq Q_r(x_r)
		=f(x_r).
		\]
		Since \(f(x_r)\geq\alpha\) for all \(r\), the sequence
		\(\{f(x_r)\}\) is nonincreasing and bounded below.
		Hence it converges to some \(\beta\geq\alpha\).
		
		We next show that \(\{x_r\}\) is bounded. Put
		\[
		K=
		\{x_0^1,\ldots,x_0^k\}
		\cup
		\bigcup_{i\in I}\mathbb B_F[a^i;f(x_0)].
		\]
		By Lemma~\ref{lemmacompact} and the finiteness of \(I\) and \(J\),
		\(K\) is compact.
		Fix \(r\geq0\) and \(j\in J\). If \(I_{r,j}\neq\emptyset\),
		choose \(i\in I_{r,j}\). Then
		\[
		\rho_F(x_{r+1}^j-a^i)
		\leq Q_r(x_{r+1})
		\leq f(x_r)
		\leq f(x_0),
		\]
		and hence
		\[
		x_{r+1}^j\in\mathbb B_F[a^i;f(x_0)]\subset K.
		\]
		If \(I_{r,j}=\emptyset\), then \(x_{r+1}^j=x_r^j\).
		Since \(x_0^j\in K\) for every \(j\in J\), induction gives
		\[
		x_r\in K^k
		\quad\text{for all }r\geq0.
		\]
		Thus \(\{x_r\}\) is bounded and has an accumulation point.
		
		Assume now that \(C^j\) is convex for every \(j\in J\). Let \(\bar x\) be any accumulation point of \(\{x_r\}\).
		Since \(C\) is closed, \(\bar x\in C\).
		Choose a subsequence such that $x_{r_q}\to\bar x.$
		Since there are only finitely many possible tuples
		\((s_{r,1},\ldots,s_{r,m})\), passing to a further
		subsequence if necessary, we may assume that
		\[
		s_{r_q,i}=s_i
		\quad\text{for all }q\text{ and }i\in I.
		\]
		Put
		\[
		I_j=\{i\in I\mid s_i=j\},\quad j\in J,
		\]
		and define
		\[
		Q(x)=\sum_{j\in J}\sum_{i\in I_j}\rho_F(x^j-a^i),
		\quad x\in\mathbb R^{nk}.
		\]
		Then \(Q_{r_q}=Q\) on \(C\). Consequently,
		\[
		f(x_{r_q+1})
		\leq Q(x_{r_q+1})
		=\min_{x\in C}Q(x)
		\leq Q(x_{r_q})
		=f(x_{r_q}).
		\]
		Letting \(q\to\infty\), we obtain $\min_{x\in C}Q(x)=\beta.$
		On the other hand, continuity of \(Q\) gives
		\[
		Q(\bar x)
		=\lim_{q\to\infty}Q(x_{r_q})
		=\lim_{q\to\infty}f(x_{r_q})
		=\beta.
		\]
		Thus \(\bar x\) minimizes \(Q\) on \(C\).
		By the product structure of \(C\), we have
		\[
		0\in
		\sum_{i\in I_j}\partial\rho_F(\bar x^j-a^i)
		+N(C^j;\bar x^j),
		\quad j\in J.
		\]
		
		Furthermore, by~\eqref{Lloyd_assignment},
		\[
		\rho_F(x_{r_q}^{s_i}-a^i)
		\leq\rho_F(x_{r_q}^j-a^i)
		\quad\text{for all }i\in I,\ j\in J.
		\]
		Letting \(q\to\infty\), we obtain
		\[
		\rho_F(\bar x^{s_i}-a^i)
		\leq\rho_F(\bar x^j-a^i)
		\quad\text{for all }i\in I,\ j\in J.
		\]
		Hence $s_i\in\mathcal A_i(\bar x)$ for all $i\in I.$
		For each \(i\in I\) and \(j\in J\setminus\{s_i\}\),
		choose $u_i^j\in\partial\rho_F(\bar x^j-a^i),$
		and set \(u_i^{s_i}=0\). Put
		\[
		u_i=(u_i^1,\ldots,u_i^k)
		\quad\text{and}\quad
		\xi=\sum_{i\in I}u_i.
		\]
		Then $u_i\in\partial q_{i,s_i}(\bar x)$ for all $i\in I,$ and Lemma~\ref{prop_subdiff_gC_h} yields
		\[
		\xi\in
		\sum_{i\in I}
		\operatorname{co}
		\left(
		\bigcup_{s\in\mathcal A_i(\bar x)}
		\partial q_{i,s}(\bar x)
		\right)
		=\partial h(\bar x).
		\]
		Moreover, for every \(j\in J\),
		\[
		\begin{aligned}
			\xi^j
			&=\sum_{i\in I\setminus I_j}u_i^j\\
			&\in
			\sum_{i\in I\setminus I_j}u_i^j
			+\sum_{i\in I_j}\partial\rho_F(\bar x^j-a^i)
			+N(C^j;\bar x^j)\\
			&\subset
			\sum_{i\in I}\partial\rho_F(\bar x^j-a^i)
			+N(C^j;\bar x^j).
		\end{aligned}
		\]
		Thus, again by Lemma~\ref{prop_subdiff_gC_h},
		\(\xi\in\partial g_C(\bar x)\). Therefore,
		\[
		\xi\in\partial g_C(\bar x)\cap\partial h(\bar x),
		\]
		which completes the proof.
\end{proof}
\begin{remark}
	Proposition~\ref{prop_Lloyd_descent} ensures boundedness
	of the iterates and convergence of the objective values.
	Under convex component constraints, it also ensures
	DC criticality of every accumulation point.
	It does not by itself establish convergence of the
	entire sequence or finite termination for every
	\(\varepsilon>0\).
\end{remark}

\subsection{A primal-dual proximal descent algorithm}\label{Sect52}

Throughout this subsection, assume that \(C^j\) is
nonempty, closed and convex for every \(j\in J\). The primal-dual relations obtained in Section~\ref{sect4}
	suggest an iterative approach to
	problem~\eqref{problem_general_constraint}. Recall that
	\[
	f_C=f+\delta_C=g_C-h
	\]
	and that $f_C=f$ on $C$.
	By Theorem~\ref{thm_TS_primal_dual_relation}, if
	$\bar x$ is a primal optimal solution, then every
	$\bar\xi\in\partial h(\bar x)$ is a dual optimal solution
	and satisfies $\bar x\in\partial g_C^*(\bar\xi).$
	By \cite[Theorem~23.5]{r}, the latter relation is
	equivalent to $\bar\xi\in\partial g_C(\bar x).$
	These relations suggest choosing a dual variable from
	$\partial h(x_r)$ and then constructing the next primal
	iterate through the subdifferential of $g_C^*$.
	For a chosen $\xi_r\in\partial h(x_r)$, the relation
	$x\in\partial g_C^*(\xi_r)$
	is equivalent to
	\[
	x\in\operatorname*{argmin}_{z\in\mathbb R^{nk}}
	\left\{
	g_C(z)-\langle\xi_r,z\rangle
	\right\}.
	\]
	To obtain a uniquely defined update, we add a quadratic
	proximal term centered at $x_r$. This construction is
	also motivated by proximal-type methods for nonconvex
	optimization, see, e.g.,
	\cite{FukushimaMine1981}.
	
	The resulting iteration is guided by the Toland--Singer
	primal-dual relations. At intermediate iterates,
	however, the selected dual variables need not solve
	the dual problem and the subdifferential relations
	alone do not certify global optimality.

Let \(x_r\in C\) be the current iterate. Choose
\begin{equation}\label{algorithm_xir}
	\xi_r\in\partial h(x_r)
\end{equation}
and define \(x_{r+1}\) as the solution of
\begin{equation}\label{algorithm_subproblem}
	\min_{x\in\mathbb R^{nk}}
	\left\{
	g_C(x)-\langle\xi_r,x\rangle
	+\frac{c_r}{2}\|x-x_r\|^2
	\right\}, 
\end{equation}
where \(c_r>0\). 
 Since the objective function in
\eqref{algorithm_subproblem} is proper, lower semicontinuous and strongly convex,
the problem has a unique solution \(x_{r+1}\), see
\cite[Proposition~3.1]{FukushimaMine1981}.
The optimality condition for \eqref{algorithm_subproblem} gives
\begin{equation}\label{algorithm_primal_dual_relation}
	\eta_{r+1}=
	\xi_r-c_r(x_{r+1}-x_r) 
	\in\partial g_C(x_{r+1}).
\end{equation}
By Theorem~23.5 in
\cite{r}, this is equivalent to
\[
x_{r+1}\in\partial g_C^*(\eta_{r+1}).
\]
Moreover,
\[
x_r+c_r^{-1}\xi_r
\in
\big(I+c_r^{-1}\partial g_C\big)(x_{r+1}),
\]
and hence
\begin{equation}\label{algorithm_resolvent}
	x_{r+1}
	=
	\big(I+c_r^{-1}\partial g_C\big)^{-1}
	\big(x_r+c_r^{-1}\xi_r\big).
\end{equation}

Thus \eqref{algorithm_xir} selects a dual variable
	$\xi_r$ from the current primal iterate, while
	\eqref{algorithm_primal_dual_relation} returns a new
	primal iterate satisfying
	\[
	x_{r+1}\in\partial g_C^*(\eta_{r+1}),
	\quad
	\eta_{r+1}
	=\xi_r-c_r(x_{r+1}-x_r).
	\]
	The proximal term therefore introduces a correction
	to the selected dual variable. The quantity
	$c_r\|x_{r+1}-x_r\|$ measures the difference between
	$\xi_r$ and $\eta_{r+1}$, which explains its use
	as a primal-dual residual.

\begin{remark}
	It follows from \eqref{algorithm_primal_dual_relation} that
	\begin{equation}\label{algorithm_residual}
		\|\xi_r-\eta_{r+1}\|
		=
		c_r\|x_{r+1}-x_r\|.
	\end{equation}
	Thus \(\|\xi_r-\eta_{r+1}\|\) provides a natural primal-dual residual
	for the stopping criterion of the algorithm. In particular, if
	\(x_{r+1}=x_r\), then \eqref{algorithm_xir} and
	\eqref{algorithm_primal_dual_relation} yield
	\[
	\partial g_C(x_r)\cap\partial h(x_r)\neq\emptyset,
	\]
	so \(x_r\) is a critical point of the DC function \(g_C-h\), see, e.g.,
	\cite{TA1}.
\end{remark}

We next make the choice of \(\xi_r\) explicit. Recall  from \eqref{active_qis} and \eqref{qis} that
\[
\mathcal A_i(x)
=
\arg\max_{s\in J} q_{i,s}(x)
\quad\text{and}\quad
q_{i,s}(x)
=
\sum_{\ell\in J,\ \ell\ne s}\rho_F(x^\ell-a^i).
\]
For each \(i\in I\), choose \(s_{r,i}\in\mathcal A_i(x_r)\). For every
\(\ell\in J\setminus\{s_{r,i}\}\), choose
\[
u_{r,i}^\ell\in\partial\rho_F(x_r^\ell-a^i)
\]
and set \(u_{r,i}^{s_{r,i}}=0\). Then we have
\[
u_{r,i}=(u_{r,i}^1,\ldots,u_{r,i}^k)
\in
\partial q_{i,s_{r,i}}(x_r)
\subset
\operatorname{co}
\left(
\bigcup_{s\in\mathcal A_i(x_r)}
\partial q_{i,s}(x_r)
\right).
\]
Now, by Lemma~\ref{prop_subdiff_gC_h}, we may choose
\begin{equation}\label{algorithm_explicit_xi}
	\xi_r=\sum_{i\in I}u_{r,i}
	\in
	\sum_{i\in I}
	\operatorname{co}
	\left(
	\bigcup_{s\in\mathcal A_i(x_r)}
	\partial q_{i,s}(x_r)
	\right)
	=
	\partial h(x_r),
\end{equation}
with
\[
\xi_r^j=
\sum_{i\in I,\;s_{r,i}\ne j}u_{r,i}^j,
\quad j\in J.
\]
The subgradients \(u_{r,i}^\ell\) can be computed explicitly by using the
subdifferential formula for the Minkowski gauge
\cite[Theorem~6.1]{he2006subdifferentials}:
\[
\partial\rho_F(z)
=
\begin{cases}
	F^\circ, & z=0,\\[1mm]
	\left\{
	u\in\mathbb R^n\;\middle|\;
	\rho_{F^\circ}(u)=1,\ 
	\langle u,z\rangle=\rho_F(z)
	\right\}, & z\ne0.
\end{cases}
\]

We next explain how the product structure makes the
	proximal update separable. Since
	$C=C^1\times\cdots\times C^k$, we have
	\[
	\delta_C(x)=\sum_{j\in J}\delta_{C^j}(x^j).
	\]
	Together with \eqref{keyg}, this yields
	\[
	g_C(x)
	=
	\sum_{j\in J}
	\left(
	\sum_{i\in I}\rho_F(x^j-a^i)
	+\delta_{C^j}(x^j)
	\right).
	\]
	Moreover,
	\[
	\langle\xi_r,x\rangle
	=\sum_{j\in J}\langle\xi_r^j,x^j\rangle
	\quad\text{and}\quad
	\|x-x_r\|^2
	=\sum_{j\in J}\|x^j-x_r^j\|^2.
	\]
	Hence, once $\xi_r$ has been selected,
	problem~\eqref{algorithm_subproblem} decomposes into
	$k$ independent strongly convex problems:
	\begin{equation}\label{algorithm_component}
		x_{r+1}^j
		=
		\operatorname*{argmin}_{z\in C^j}
		\left\{
		\sum_{i\in I}\rho_F(z-a^i)
		-\langle\xi_r^j,z\rangle
		+\frac{c_r}{2}\|z-x_r^j\|^2
		\right\},
		\quad j\in J.
	\end{equation}
	
	Each component problem has a unique solution and can
	be solved independently of the others. Thus the
	primal update requires solving $k$ convex problems
	in $\mathbb R^n$ rather than one coupled problem in
	$\mathbb R^{nk}$. Although the selection of $\xi_r$
	depends on the full current iterate, the subsequent
	component problems are independent.
	This implementation uses the primal-dual relations
	without requiring explicit evaluation of $h^*$ or
	$g_C^*$ at each iteration.
The resulting procedure is summarized below.

\begin{algorithm}[H]
	\caption{Primal-dual proximal descent algorithm}
	\label{alg_proximal_descent}
	\begin{algorithmic}[1]
		\STATE Choose \(x_0\in C\), a sequence
		\(\{c_r\}\subset(0,\infty)\), a tolerance \(\varepsilon>0\)
		and set \(r=0\).
		\STATE For each \(i\in I\), choose
		\(s_{r,i}\in\mathcal A_i(x_r)\).
		\STATE For each \(i\in I\) and
		\(\ell\in J\setminus\{s_{r,i}\}\), choose
		\(u_{r,i}^\ell\in\partial\rho_F(x_r^\ell-a^i)\) and set
		\(u_{r,i}^{s_{r,i}}=0\).
		\STATE Compute \(\xi_r\) by \eqref{algorithm_explicit_xi}.
		\STATE Compute \(x_{r+1}\) from \eqref{algorithm_resolvent}, or equivalently,
		compute each component \(x_{r+1}^j\), \(j\in J\), from
		\eqref{algorithm_component}.
		\IF{\(c_r\|x_{r+1}-x_r\|\leq\varepsilon\)}
		\STATE Return $x_{r+1}$ and stop.
		\ELSE
		\STATE Set \(r=r+1\) and return to Step 2.
		\ENDIF
	\end{algorithmic}
\end{algorithm}

We now establish a sufficient descent property of the proposed method.

\begin{proposition}\label{prop_algorithm_descent}
	Let \(x_r\in C\), let \(\xi_r\) satisfy
	\eqref{algorithm_xir} and let \(x_{r+1}\) be the solution of
	\eqref{algorithm_subproblem}. Then
	\begin{equation}\label{algorithm_descent}
		f(x_{r+1})
		\leq
		f(x_r)-c_r\|x_{r+1}-x_r\|^2.
	\end{equation}
\end{proposition}

\begin{proof}
		By \eqref{algorithm_primal_dual_relation} and the subgradient
		inequality, we have
		\[
		g_C(x_{r+1})-g_C(x_r)
		\leq
		\langle\xi_r,x_{r+1}-x_r\rangle
		-c_r\|x_{r+1}-x_r\|^2.
		\]
		On the other hand, since \(\xi_r\in\partial h(x_r)\),
		\[
		h(x_{r+1})-h(x_r)
		\geq
		\langle\xi_r,x_{r+1}-x_r\rangle.
		\]
		Since \(x_r,x_{r+1}\in C\) and \(f=f_C=g_C-h\) on \(C\),
		combining these inequalities yields \eqref{algorithm_descent}.
\end{proof}

Proposition~\ref{prop_algorithm_descent} shows that the full proximal
step already provides sufficient descent, and therefore no additional
line-search procedure is required. Moreover,
\eqref{algorithm_residual} provides a natural primal-dual stopping
criterion.

The following convergence result is motivated by
\cite[Theorem~4.1]{FukushimaMine1981}, but is established here directly
for the nonsmooth DC structure of problem~\eqref{problem_general_constraint}.

 \begin{theorem}\label{thm_algorithm_convergence}
		Assume that the iterative scheme in
		Algorithm~\ref{alg_proximal_descent}, without the stopping
		criterion, generates a sequence \(\{x_r\}\) and that there exist
		\(\underline c,\overline c>0\) such that
		\[
		0<\underline c\leq c_r\leq\overline c
		\quad\text{for every }r.
		\]
		Then \(\{x_r\}\) is bounded and has an accumulation point.
		Moreover,
		\begin{equation}\label{algorithm_steps_zero}
			\|x_{r+1}-x_r\|\to0
		\end{equation}
		and
		\[
		\|\xi_r-\eta_{r+1}\|\to0.
		\]
		Every accumulation point \(\bar x\) of \(\{x_r\}\) satisfies
		\begin{equation}\label{algorithm_critical}
			\partial g_C(\bar x)\cap\partial h(\bar x)\neq\emptyset.
		\end{equation}
		Equivalently, there exists
		\[
		\bar\xi\in
		\sum_{i\in I}
		\operatorname{co}
		\left(
		\bigcup_{s\in\mathcal A_i(\bar x)}
		\partial q_{i,s}(\bar x)
		\right)
		\]
		such that
		\[
		\bar\xi^j\in
		\sum_{i\in I}\partial\rho_F(\bar x^j-a^i)
		+N(C^j;\bar x^j),
		\quad j\in J.
		\]
	\end{theorem}
	
	\begin{proof}
		By Proposition~\ref{prop_algorithm_descent},
		for every \(N\geq0\), we have
		\begin{equation}\label{algorithm_sum_descent}
			\sum_{r=0}^N c_r\|x_{r+1}-x_r\|^2
			\leq f(x_0)-f(x_{N+1})
			\leq f(x_0)-\alpha.
		\end{equation}
		Since \(c_r\geq\underline c\), it follows that
		\begin{equation}\label{algorithm_square_summable}
			\sum_{r=0}^{\infty}\|x_{r+1}-x_r\|^2<\infty.
		\end{equation}
		This proves~\eqref{algorithm_steps_zero}.
		Combining this with~\eqref{algorithm_residual} and
		\(c_r\leq\overline c\), we obtain $\|\xi_r-\eta_{r+1}\|\to0.$
		
		We next show that \(\{x_r\}\) is bounded.
		For each \(r\geq0\), put
		\[
		I_{r,j}=\{i\in I\mid s_{r,i}=j\},\quad j\in J,
		\]
		and define
		\[
		Q_r(x)=
		\sum_{j\in J}\sum_{i\in I_{r,j}}\rho_F(x^j-a^i),
		\quad x\in C.
		\]
		Since \(s_{r,i}\in\mathcal A_i(x_r)\), we have
		\[
		\rho_F(x_r^{s_{r,i}}-a^i)
		=\min_{j\in J}\rho_F(x_r^j-a^i),
		\quad i\in I,
		\]
		and hence $Q_r(x_r)=f(x_r).$
		For \(j\in J\) and \(i\in I\setminus I_{r,j}\), set
		\[
		D_{r,i}^j(z)=
		\rho_F(z-a^i)-\rho_F(x_r^j-a^i)
		-\langle u_{r,i}^j,z-x_r^j\rangle,
		\quad z\in\mathbb R^n.
		\]
		Since \(u_{r,i}^j\in\partial\rho_F(x_r^j-a^i)\),
		the subgradient inequality gives
		\[
		D_{r,i}^j(z)\geq0
		\quad\text{for all }z\in\mathbb R^n.
		\]
		By~\eqref{algorithm_explicit_xi}, for every \(x\in C\),
		\[
		\begin{aligned}
			g(x)-g(x_r)-\langle\xi_r,x-x_r\rangle
			&=
			\sum_{j\in J}\sum_{i\in I_{r,j}}
			\bigl(\rho_F(x^j-a^i)-\rho_F(x_r^j-a^i)\bigr)\\
			&\quad+
			\sum_{j\in J}\sum_{i\in I\setminus I_{r,j}}
			D_{r,i}^j(x^j)\\
			&=
			Q_r(x)-Q_r(x_r)
			+\sum_{j\in J}\sum_{i\in I\setminus I_{r,j}}
			D_{r,i}^j(x^j).
		\end{aligned}
		\]
		On the other hand, optimality of \(x_{r+1}\)
		in~\eqref{algorithm_subproblem} gives
		\[
		g(x_{r+1})-g(x_r)
		-\langle\xi_r,x_{r+1}-x_r\rangle
		+\frac{c_r}{2}\|x_{r+1}-x_r\|^2
		\leq0.
		\]
		Combining these relations, we obtain
		\[
		Q_r(x_{r+1})
		+\sum_{j\in J}\sum_{i\in I\setminus I_{r,j}}
		D_{r,i}^j(x_{r+1}^j)
		+\frac{c_r}{2}\|x_{r+1}-x_r\|^2
		\leq f(x_r).
		\]
		Consequently,
		\[
		Q_r(x_{r+1})\leq f(x_r)\leq f(x_0).
		\]
		Put
		\[
		K=
		\{x_0^1,\ldots,x_0^k\}
		\cup\bigcup_{i\in I}\mathbb B_F[a^i;f(x_0)].
		\]
		By the compactness of the generalized closed balls
		and the finiteness of \(I\) and \(J\), \(K\) is compact.
		Fix \(r\geq0\) and \(j\in J\).
		If \(I_{r,j}\neq\emptyset\), choose \(i\in I_{r,j}\).
		Then
		\[
		\rho_F(x_{r+1}^j-a^i)
		\leq Q_r(x_{r+1})
		\leq f(x_0),
		\]
		and hence
		\[
		x_{r+1}^j\in \mathbb B_F[a^i;f(x_0)]\subset K.
		\]
		
		If \(I_{r,j}=\emptyset\), then
		\[
		\xi_r^j=\sum_{i\in I}u_{r,i}^j
		\in\sum_{i\in I}\partial\rho_F(x_r^j-a^i).
		\]
		Thus, for every \(z\in C^j\),
		\[
		\sum_{i\in I}\rho_F(z-a^i)
		\geq
		\sum_{i\in I}\rho_F(x_r^j-a^i)
		+\langle\xi_r^j,z-x_r^j\rangle.
		\]
		Therefore,
		\[
		\begin{aligned}
			&\sum_{i\in I}\rho_F(z-a^i)-\langle\xi_r^j,z\rangle
			+\frac{c_r}{2}\|z-x_r^j\|^2\\
			&\qquad\geq
			\sum_{i\in I}\rho_F(x_r^j-a^i)
			-\langle\xi_r^j,x_r^j\rangle
			+\frac{c_r}{2}\|z-x_r^j\|^2.
		\end{aligned}
		\]
		Since \(x_r^j\in C^j\) and \(c_r>0\), the unique solution
		of~\eqref{algorithm_component} is \(x_r^j\).
		Hence \(x_{r+1}^j=x_r^j\).
		
		Since \(x_0^j\in K\) for every \(j\in J\), induction gives $	x_r\in K^k$ for all $r\geq0.$
		Thus \(\{x_r\}\) is bounded and has an accumulation point.
		
		Let \(\bar x\) be any accumulation point of \(\{x_r\}\).
		Since \(C\) is closed, \(\bar x\in C\).
		Passing to a subsequence if necessary, suppose that
		\(x_{r_q}\to\bar x\). It follows
		from~\eqref{algorithm_steps_zero} that
		\begin{equation}\label{htxq}
			x_{r_q+1}\to\bar x.
		\end{equation}
		By Lemma~\ref{lemmarho0}(iv), the function \(\rho_F\) is
		\(\|F^\circ\|\)-Lipschitz continuous.
		Thus, for every \(i\in I\) and \(s\in J\), the function
		\[
		q_{i,s}(x)
		=
		\sum_{\ell\in J,\ \ell\ne s}\rho_F(x^\ell-a^i)
		\]
		is \(\sqrt{k-1}\|F^\circ\|\)-Lipschitz continuous on
		\(\mathbb R^{nk}\). Indeed, for any \(x,y\in\mathbb R^{nk}\),
		we have
		\[
		\begin{aligned}
			|q_{i,s}(x)-q_{i,s}(y)|
			&\leq
			\|F^\circ\|
			\sum_{\ell\in J,\ \ell\ne s}\|x^\ell-y^\ell\|\\
			&\leq
			\sqrt{k-1}\|F^\circ\|\|x-y\|.
		\end{aligned}
		\]
		Since a finite maximum of Lipschitz continuous functions
		with a common Lipschitz constant has the same Lipschitz
		constant, the function
		\[
		x\mapsto\max_{s\in J}q_{i,s}(x)
		\]
		is also \(\sqrt{k-1}\|F^\circ\|\)-Lipschitz continuous.
		Consequently, \(h\) is
		\(m\sqrt{k-1}\|F^\circ\|\)-Lipschitz continuous on
		\(\mathbb R^{nk}\).
		Since \(\xi_{r_q}\in\partial h(x_{r_q})\), it follows from
		\cite[Proposition~7.38]{mordukhovich2023easy} that
		\[
		\|\xi_{r_q}\|
		\leq m\sqrt{k-1}\|F^\circ\|
		\quad\text{for every }q.
		\]
		Hence \(\{\xi_{r_q}\}\) is bounded.
		Passing to a further subsequence if necessary,
		suppose that \(\xi_{r_q}\to\bar\xi\).
		Since \(h\) is a proper closed convex function,
		it follows from \cite[Theorem~24.4]{r} that the graph
		of \(\partial h\) is closed.
		Hence \(\bar\xi\in\partial h(\bar x)\).
		
		On the other hand, since \(c_{r_q}\leq\overline c\),
		it follows from~\eqref{algorithm_primal_dual_relation}
		and~\eqref{algorithm_steps_zero} that
		\[
		c_{r_q}(x_{r_q+1}-x_{r_q})\to0,
		\]
		and hence \(\eta_{r_q+1}\to\bar\xi\), where
		\[
		\eta_{r_q+1}\in\partial g_C(x_{r_q+1}).
		\]
		Combining this with~\eqref{htxq} and the closedness
		of the graph of \(\partial g_C\)
		(see \cite[Theorem~24.4]{r}), we obtain
		\(\bar\xi\in\partial g_C(\bar x)\). Thus
		\[
		\bar\xi\in\partial g_C(\bar x)\cap\partial h(\bar x),
		\]
		which proves~\eqref{algorithm_critical}.
		
		Finally, the explicit characterization follows directly
		from Lemma~\ref{prop_subdiff_gC_h}.
	\end{proof}

\begin{remark}
	Under the assumptions of
	Theorem~\ref{thm_algorithm_convergence},
	Algorithm~\ref{alg_proximal_descent} terminates after
	finitely many iterations for every \(\varepsilon>0\).
	However, DC criticality of an accumulation point does
	not imply that it belongs to \(S\).
	If the sequence generated without the stopping criterion
	satisfies \(f(x_r)\to\alpha\), then
	Theorem~\ref{thm_generalized_tykhonov} yields
	\(d(x_r,S)\to0\).
	If, in addition, \(S=\{\bar x\}\), then \(x_r\to\bar x\).
\end{remark}

Under the assumptions of
Proposition~\ref{prop_euclidean_error_bound},
an estimate \(f(x_r)-\alpha\leq\varepsilon_r\), where
\(\varepsilon_r\geq0\), yields
\[
\|x_r-\bar x\|
\leq\sqrt{\frac{2\varepsilon_r}{\mu}}.
\]
Under the assumptions of
Proposition~\ref{prop_polyhedral_error_bound},
the same estimate yields
\[
d(x_r,S)\leq\kappa\varepsilon_r.
\]
 
{\color{blue}\begin{corollary}\label{cor_algorithm_euclidean}
		Assume that the hypotheses of
		Proposition~\ref{prop_euclidean_error_bound} hold.
		Let \(\{x_r\}\) be generated by
		Algorithm~\ref{alg_proximal_descent}, without the stopping
		criterion, and assume that
		\[
		0<\underline c\leq c_r\leq\overline c
		\quad\text{for all }r.
		\]
		Then
		\[
		x_r\to\bar x,
		\qquad f(x_r)\to\alpha,
		\]
		where \(\bar x\) is the unique solution.
		Moreover,
		\[
		\|x_r-\bar x\|
		\leq\sqrt{\frac{2}{\mu}}
		\bigl(f(x_r)-\alpha\bigr)^{1/2}
		\quad\text{for all }r.
		\]
	\end{corollary}
	
	\begin{proof}
		By Proposition~\ref{prop_euclidean_error_bound},
		\(S=\{\bar x\}\). Put
		\[
		I_j=A[\bar x^j],\quad j\in J.
		\]
		By~\eqref{constant_attraction},
		\[
		A[x^j]=I_j
		\quad\text{for all }x\in C,\ j\in J.
		\]
		Define
		\[
		Q(x)=\sum_{j\in J}\sum_{i\in I_j}\|x^j-a^i\|,
		\qquad x\in\mathbb R^{nk}.
		\]
		Then \(Q\) is convex and \(Q=f\) on \(C\).
		Since \(C\) is compact, \(\{x_r\}\) has an accumulation point.
		Let \(x^*\in C\) be any accumulation point of \(\{x_r\}\). By
		Theorem~\ref{thm_algorithm_convergence}, there exists
		\[
		\xi^*\in\partial g_C(x^*)\cap\partial h(x^*).
		\]
		For each \(i\in I\), let \(s_i\) be the unique index
		such that \(i\in I_{s_i}\). Then
		\[
		\mathcal A_i(x^*)=\{s_i\}.
		\]
		Moreover, if \(i\notin I_j\), then \(x^{*j}\neq a^i\).
		Indeed, \(x^{*j}=a^i\) would imply
		\[
		\|x^{*j}-a^i\|=0
		=\min_{\ell\in J}\|x^{*\ell}-a^i\|,
		\]
		and hence \(i\in A[x^{*j}]=I_j\), a contradiction.
		
		Thus, by Lemma~\ref{prop_subdiff_gC_h},
		\[
		\xi^{*j}
		=\sum_{i\in I\setminus I_j}
		\frac{x^{*j}-a^i}{\|x^{*j}-a^i\|},
		\quad j\in J.
		\]
		On the other hand, \(\xi^*\in\partial g_C(x^*)\) gives
		\[
		\xi^{*j}\in
		\sum_{i\in I_j}\partial\|\cdot\|(x^{*j}-a^i)
		+\sum_{i\in I\setminus I_j}
		\frac{x^{*j}-a^i}{\|x^{*j}-a^i\|}
		+N(C^j;x^{*j}).
		\]
		Therefore,
		\[
		0\in
		\sum_{i\in I_j}\partial\|\cdot\|(x^{*j}-a^i)
		+N(C^j;x^{*j}),
		\quad j\in J,
		\]
		and hence
		\[
		0\in\partial(Q+\delta_C)(x^*).
		\]
		Since \(Q+\delta_C\) is convex,
		\[
		x^*\in\operatorname*{argmin}_{x\in C}Q(x)
		=S=\{\bar x\}.
		\]
		Thus every accumulation point of \(\{x_r\}\) equals
		\(\bar x\). Compactness of \(C\) yields \(x_r\to\bar x\).
		By continuity, \(f(x_r)\to f(\bar x)=\alpha\).
		The error estimate follows from
		Proposition~\ref{prop_euclidean_error_bound}.
\end{proof}}
\section{Numerical experiments}\label{sect6}

In this section, we illustrate the numerical behavior of the
algorithms presented in Section~\ref{Sect5}. We first compare
the alternating location--allocation method with the primal-dual
proximal method. We then examine the influence of the proximal
parameter and initialization, followed by a comparison with DCA.
All experiments use the same constrained Euclidean instance.

\subsection{Experimental setting}\label{subsect_experimental_setting}

We consider $m=1000$ demand points and $k=4$ centers in $\mathbb R^2$.
Following the geometry in \cite[Example~7.3]{Nam2018}, we generate
250 independent points uniformly with respect to area in each
of four disks of radius $0.3$ centered at
\[
(2,2),\qquad(4,2),\qquad(4,4),\qquad(2,4).
\]
We take $\rho_F=\|\cdot\|$ and
\[
C=C^1\times\cdots\times C^4,\text{ where }
C^j=\{z\in\mathbb R^2\mid\|z-(3,3)\|_2\leq0.3\}.
\]

Since the component constraint sets coincide, \(C\) contains
configurations with \(x^1=\cdots=x^4\). At such configurations,
all attraction sets equal \(I\). Thus condition~{\rm (i)} of
Proposition~\ref{prop_euclidean_error_bound} is not satisfied.
The experiments illustrate the algorithms in the general
setting of Section~\ref{Sect5}, rather than the special case
covered by that proposition.

The reported objective values are computed from
\[
f(x)=\sum_{i=1}^{1000}\min_{1\leq j\leq4}\|x^j-a^i\|_2
\]
without normalization.

The demand points are generated using NumPy's default random
generator with seed 20260929. Using seed 20260930, we generate
100 initial points in $C$, with their components independent
and uniform with respect to area in the constraint disk.
This is a new reproducible sample rather than the original
random sample of the reference example. The same data and
initial points are used for all methods.

We abbreviate Algorithm~\ref{alg_constrained_Lloyd} as ALA.
Ties in the assignment and active-index selection are resolved
by choosing the smallest index. Empty groups in ALA retain
their current centers. For all comparisons, we use the common
stopping criterion
\[
\|x_{r+1}-x_r\|\leq10^{-6}
\]
and a maximum of 500 iterations. Thus this criterion replaces
the proximal residual criterion in
Algorithm~\ref{alg_proximal_descent} for the present experiments.
We also record the proximal residual
$c_r\|x_{r+1}-x_r\|$.

The common step tolerance does not impose a common
proximal residual tolerance when the parameters differ.
The exact component minimizers required in the theoretical
analysis are approximated numerically, with the accuracy
assessed by feasibility and first-order optimality residuals.
The component problems are solved by SLSQP with analytic gradients,
followed by refinement of the first-order optimality equations.
Each component objective is divided by its number of demand terms
and the SLSQP tolerance is $10^{-13}$. Feasibility and the residual
of the unscaled first-order optimality inclusion are checked after
refinement. The data disks are disjoint from the constraint disk,
so the Euclidean distance terms are smooth on the feasible set.
No smoothing or penalty approximation is used.

For a component objective $\psi$ and a feasible point $z$,
the optimality residual is
\[
\operatorname{dist}
\bigl(0,\nabla\psi(z)+N(C^j;z)\bigr),
\]
where $\psi$ denotes the unscaled component objective.

The implementation uses Python 3.12.14, NumPy 2.3.5 and SciPy 1.17.0
on an Intel Xeon Platinum 8573C processor, with the OpenBLAS thread
count set to one. All methods are run in one batch, with a separate
untimed warmup for each method. Their execution order is randomized
for each initial point using seed 20260930. Elapsed times include
the outer iterations and component solves but exclude data generation
and file output.

All 1000 runs reach the stopping criterion before the iteration limit.
The maximum component optimality residual is less than
$2.5\times10^{-12}$. The computed iterates satisfy
\[
f(x_r)-f(x_{r+1})-c_r\|x_{r+1}-x_r\|^2\geq-10^{-10},
\]
where $c_r=0$ for ALA and DCA. For ALA, this inequality is simply
the monotonicity estimate of Proposition~\ref{prop_Lloyd_descent}.
For the proximal method, it is the sufficient descent estimate
of Proposition~\ref{prop_algorithm_descent}.

\subsection{Comparison of the location--allocation and proximal algorithms}
\label{subsect_Lloyd_comparison}

We first compare ALA with the proximal method using $c_r\equiv1$
and the variable choice
\[
c_r=0.5+4.5(0.9)^r,\qquad r\geq0.
\]
The variable sequence satisfies $0.5\leq c_r\leq5$.
Table~\ref{tab_Lloyd_comparison} reports the results over the
100 common initial points.

\begin{table}[htbp]
	\centering
	\caption{Comparison of ALA and the proximal method.}
	\label{tab_Lloyd_comparison}
	\begin{tabular}{lrrr}
		\toprule
		Method & Mean iterations & Median time (s) & Mean final objective\\
		\midrule
		ALA & 3.50 & 0.0189 & 1153.135462\\
		Proximal, $c=1$ & 8.81 & 0.1551 & 1154.204853\\
		Proximal, variable $c_r$ & 8.88 & 0.1564 & 1154.204853\\
		\bottomrule
	\end{tabular}
\end{table}

ALA requires fewer iterations on average and less median elapsed
time on this instance. Each proximal choice gives a smaller final
objective than ALA in two runs, agrees within $10^{-6}$ in 92 runs
and gives a larger value in six runs. The improvements in the
two runs favoring proximal are approximately $1.04\times10^{-5}$.

To supplement the step-based comparison, for each initial
point we set a common objective target equal to the smallest
terminal objective among these three methods plus $10^{-6}$. ALA reaches this target in 98 runs and each proximal
choice reaches it in 94 runs. On the 92 initial points for which
all three methods reach the target, the median iteration counts
are 2, 5 and 5 for ALA, proximal with $c=1$ and proximal with
variable $c_r$, respectively.

\begin{figure}[htbp]
	\centering
	\includegraphics[width=\textwidth]{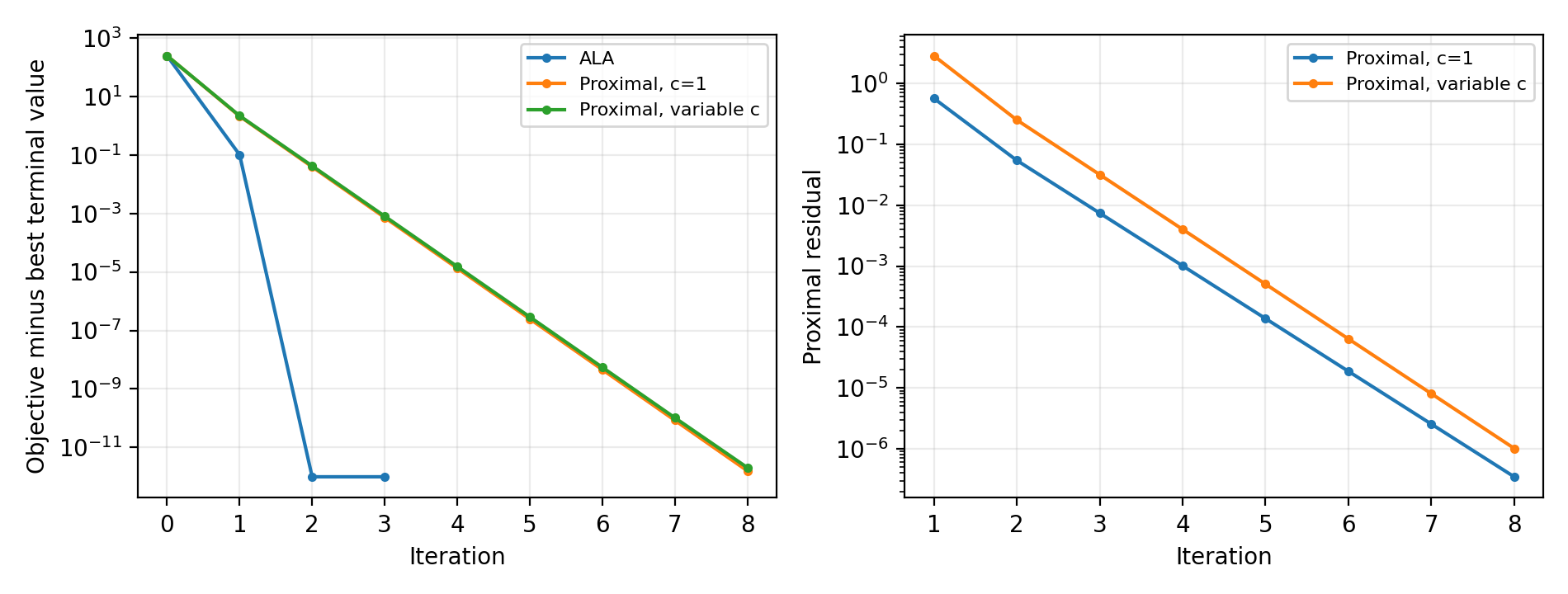}
	\caption{Objective decrease and proximal residual for the first
		initial point. Objective differences below $10^{-12}$ are displayed
		at $10^{-12}$ for the logarithmic scale.}
	\label{fig_numerical_descent}
\end{figure}

Figure~\ref{fig_numerical_descent} shows the objective decrease
and proximal residual for the first generated initial point.
The objective difference is measured relative to the smallest
terminal value among the three methods for that initial point.
The figure illustrates one run and does not represent a global
optimality certificate.

\subsection{Influence of the proximal parameter}

We next compare the variable choice above with fixed parameters
$c\in\{0.5,1,2,5,50,100,500\}$. The results are reported in
Table~\ref{tab_parameter_c}.

\begin{table}[htbp]
	\centering
	\caption{Effect of the proximal parameter over 100 common initial points.}
	\label{tab_parameter_c}
	\begin{tabular}{lrr}
		\toprule
		Parameter & Mean iterations & Median time (s)\\
		\midrule
		$c=0.5$ & 8.81 & 0.1390\\
		$c=1$ & 8.81 & 0.1551\\
		$c=2$ & 8.86 & 0.1406\\
		$c=5$ & 8.92 & 0.1559\\
		$c=50$ & 9.62 & 0.1642\\
		$c=100$ & 10.34 & 0.1947\\
		$c=500$ & 15.57 & 0.3260\\
		Variable $c_r$ & 8.88 & 0.1564\\
		\bottomrule
	\end{tabular}
\end{table}

The smaller fixed parameters give similar iteration counts.
Increasing $c$ to 50, 100 and 500 increases the average number
of iterations. For each initial point, the terminal objective
values for $c\in\{0.5,1,2,5,50,100\}$ and variable $c_r$ agree
within $10^{-6}$. Relative to $c=1$, the choice $c=500$ gives a
smaller terminal objective in one run, agrees within $10^{-6}$
in 97 runs and gives a larger value in two runs.
Thus a larger proximal parameter can affect both the iteration
count and the computed endpoint, but does not provide a systematic
improvement on this instance.

\subsection{Sensitivity to initialization}

Table~\ref{tab_initialization} summarizes the variation in terminal
objective values over the same 100 initial points. Here $N_{\rm best}$ is the number of runs whose final
objective values lie within $10^{-6}$ of the best observed
value, approximately $1124.204032$.
 This value is not asserted to be
the global minimum.

\begin{table}[htbp]
	\centering
	\caption{Sensitivity to initialization on the 1000-point instance.}
	\label{tab_initialization}
	\begin{tabular}{lrrrr}
		\toprule
		Method & Minimum & Median & Maximum & $N_{\rm best}$\\
		\midrule
		ALA & 1124.204032 & 1175.746428 & 1228.596120 & 47\\
		Proximal, $c=1$ & 1124.204032 & 1175.746428 & 1228.596120 & 45\\
		Proximal, variable $c_r$ & 1124.204032 & 1175.746428 & 1228.596120 & 45\\
		\bottomrule
	\end{tabular}
\end{table}

The variation in final objective values shows that reaching a
small step or proximal residual does not ensure the same objective
value across initial points. This is consistent with the criticality
conclusion of Theorem~\ref{thm_algorithm_convergence}, which does not
assert convergence to a global solution.

\subsection{Comparison with DCA}\label{subsect_DCA_comparison}

Finally, we compare the proximal method with DCA in \cite{TA1} for the original
decomposition $f_C=g_C-h$. Using the same subgradient selection,
DCA computes
\[
\xi_r\in\partial h(x_r),
\qquad
x_{r+1}\in\operatorname*{argmin}_{x\in C}
\{g(x)-\langle\xi_r,x\rangle\}.
\]
Thus its component subproblems are obtained from
\eqref{algorithm_component} by omitting the quadratic term.
For fixed $c>0$, the proximal method is itself DCA for the
regularized decomposition
\[
f_C(x)
=\left(g_C(x)+\frac c2\|x\|^2\right)
-\left(h(x)+\frac c2\|x\|^2\right).
\]
The comparison therefore concerns the choice of decomposition
and proximal parameter.

\begin{table}[htbp]
	\centering
	\caption{Comparison with DCA using the original decomposition.}
	\label{tab_DCA_example53}
	\begin{tabular}{lrr}
		\toprule
		Method & Mean iterations & Median time (s)\\
		\midrule
		DCA & 8.80 & 0.1483\\
		Proximal, $c=1$ & 8.81 & 0.1551\\
		Proximal, variable $c_r$ & 8.88 & 0.1564\\
		\bottomrule
	\end{tabular}
\end{table}

For each initial point, DCA and the two proximal choices in
Table~\ref{tab_DCA_example53} give terminal objectives agreeing
within $10^{-6}$. The variable proximal choice takes the same
number of iterations as DCA in 92 runs and more iterations in
eight runs. All three methods reach the common objective target,
defined as the smallest of their terminal values plus $10^{-6}$
for each initial point, with a median of five iterations.
The results show comparable iteration counts for these parameter
choices and do not establish a computational advantage over DCA.

\section{Concluding remarks}\label{conclu}

We have studied a generalized multi-source Weber problem with product-form
constraint sets by using Minkowski gauge functions. We established the existence
of solutions and derived sufficient conditions for compactness of the solution set
and uniqueness of the solution. We established metric well-setness and derived sufficient
conditions for Tykhonov well-posedness. We also clarified the
relationship between metric well-setness and error bounds,
and obtained a global error bound of order \(1/2\) in the
Euclidean case and a global linear error bound when
the gauge set and component constraint sets are polytopes. Under convexity of the
constraint sets, we derived a Toland--Singer dual formulation together with
explicit primal-dual optimality relations. Motivated by these relations, we developed a primal-dual
proximal descent algorithm and established boundedness of
its iterates, its sufficient descent property, and criticality
of every accumulation point. Under the assumptions of the
Euclidean error-bound result, the generated sequence converges
to the unique global solution. We also described a constrained
alternating location--allocation method and established
boundedness of its iterates, convergence of its objective
values, and criticality of every accumulation point. The numerical experiments illustrate the
behavior of the proximal method and its dependence on the parameter
and initialization, without establishing a general speed advantage
over the comparison methods.

%\newpage
%\printbibliography

\end{document}